\documentclass[12pt]{article}
\usepackage{amsthm,amssymb,amsmath}
\usepackage[usenames,dvipsnames]{color}
\usepackage{todonotes}
\usepackage{dsfont}
\usepackage{tikz}
\usetikzlibrary{arrows,automata,positioning}
\usepackage{soul}

\RequirePackage[colorlinks,citecolor=blue,urlcolor=blue,linkcolor=blue]{hyperref}
\hypersetup{
colorlinks = true,
citecolor=blue,
urlcolor=blue,
linkcolor=blue,
pdfkeywords = {reinforcement model, P\'olya urn,  stochastic approximation algorithm, stable equilibria}, 
pdfpagemode = UseNone
}

\newcommand{\mc}[1]{\mathcal{#1}}
\newcommand{\mf}[1]{\mathfrak{#1}}
\newcommand\1{\mathds{1}}
\newcommand{\indic}[1]{\1_{\{#1\}}}
\newcommand{\R}{\mathbb{R}}
\newcommand{\N}{\mathbb{N}}
\newcommand{\Z}{\mathbb{Z}}
\newcommand{\F}{\mathbb{F}}

\renewcommand{\P}{\mathbb{P}}
\newcommand{\E}{\mathbb{E}}
\newcommand{\Var}{\mathop{\mathrm{Var}}}
\DeclareMathOperator{\supp}{supp}
\DeclareMathOperator{\ri}{ri}

\newcommand{\eps}{\varepsilon}

\newcommand{\Vs}{\mc{V}_*}
\newcommand{\Vsp}{\mc{V}'_*}

\newcommand{\sss}{\scriptscriptstyle}
\newcommand{\blank}[1]{}
\newcommand{\bs}[1]{\boldsymbol{#1}}

\newcommand{\pa}{\boldsymbol{p}_{\mc{A}}}
\newcommand{\Ma}{\boldsymbol{M}_{\mc{A}}}
\newcommand{\tMa}{\widetilde{\boldsymbol{M}}_{\mc{A}}}
\newcommand{\tMai}{\widetilde{\boldsymbol{M}}_{\mc{A}}|_{I_*}}
\newcommand{\x}{\boldsymbol{x}}
\newcommand{\y}{\boldsymbol{y}}

\newcommand{\bt}{\overline{N}}

\newtheorem{theorem}{Theorem}[section]
\newtheorem*{theorem*}{Theorem}
\newtheorem{lemma}[theorem]{Lemma}
\newtheorem{proposition}[theorem]{Proposition}
\newtheorem{corollary}[theorem]{Corollary}
\newtheorem{conjecture}[theorem]{Conjecture}
\theoremstyle{definition}
\newtheorem{definition}{Definition}
\theoremstyle{remark}
\newtheorem{remark}[theorem]{Remark}
\newtheorem{example}[theorem]{Example}

\newcommand{\X}{\boldsymbol{X}}
\newcommand{\cdist}{\overset{\mc{D}}{\longrightarrow}}

\newcommand{\reg}{\mathrm{reg}}
\newcommand{\dist}{\mathop{\mathrm{dist}}\nolimits}
\newcommand{\ed}{\overset{d}{=}}

\newcommand{\Startdef}{$\blacktriangleright$}
\newcommand{\Enddef}{\hfill $\blacktriangleleft$}

\title{Infinite WARM graphs II: Critical regime}
\author{Mark Holmes and Victor Kleptsyn}
\begin{document}

\maketitle
\begin{abstract}
We examine the behaviour of a class of reinforcement models\linebreak(called WARMs) which are among the models loosely described as  ``interacting Polya urns''.   Of particular interest is the graphical setting in which the edges represent different colours of balls.  Independent Poisson processes are associated to the vertices of the graph, and when a Poisson firing occurs at a vertex $v$, one of the edges incident to $v$ is (selected and) reinforced.  The strength of reinforcement is expressed via a parameter $\alpha$, which in this paper is set to the ``critical'' value $\alpha=1$ (corresponding to \emph{linear reinforcement}).  The main quantity of study in such models is the limiting linear growth rate of the number of times that each colour is selected (and in particular for which colours this is non-zero).

For finite colour sets $E$ we prove in complete generality that the a.s.~limit exists and is supported on the set of (non-linearly unstable) equilibria of a deterministic dynamical system.  The limit can be deterministic or random (with explicit criteria for each), but the set of colours that vanish is deterministic.  We provide a ``checkable'' criterion that enables us to explicitly determine the limits  for many examples.  
We conjecture that (for Poisson clocks with equal rates) on $\Z$ with nearest neighbour edges every edge is selected equally often in the limit.  We prove a version of this result on $\Z_+$.    The proofs of the main results are based on martingale arguments and coupling. 
\end{abstract}

\tableofcontents 

\section{Introduction and main results}\label{s:intro}
\subsection{History, motivation and general questions}
WARMs are a class of models introduced in \cite{WARM1} that are generalisations of P\'olya's urn.  In such a model there is some set of colours $E$ (which could be finite or countably infinite), and a (finite or countable) collection $\mathcal{A}$ of nonempty subsets of $E$.  Each $e\in E$ is in some $A\in \mc{A}$. Each $A\in \mathcal{A}$ has an associated Poisson point process $\Lambda_A$ (with strictly positive rates $\bs{\lambda}=(\lambda_A)_{A\in \mc{A}}$), and the $(\Lambda_A)_{A\in \mathcal{A}}$ are independent.  Starting with initial tallies $N_e(0)=1$ for each $e \in E$, the process evolves as follows:  whenever a Poisson clock $\Lambda_A$  rings for some $A\in \mathcal{A}$ at time $t$, a colour is chosen from those in $A$, with $e\in A$ being chosen with probability 
\[\dfrac{(N_{e}(t-))^\alpha}{\sum_{f \in A}(N_{f}(t-))^\alpha},\]
 and then 1 is added to the tally of the chosen colour, i.e.~$N_e(t)=N_{e}(t-)+1$ if $e$ is the chosen colour.  One is interested in $\X=(X_e)_{e \in E}$ where $X_e=\lim_{t \to \infty}t^{-1}N_e(t)$, and in particular whether or not the limits exist and are non-zero.    
 
In \cite{WARM1} the set  of colours $E=\{1,2,\dots, k\}$ is finite, and in this case the problem can be rephrased in discrete-time, with $N_e(0)=1$ for each $e\in E$, and $N_e(n)$ denoting the tally of the colour $e\in E$ after $n$ balls have been added to the system.  When $E$ is infinite, some additional conditions are required in order to ensure that the model is even well defined.  Of particular interest is the ``graph setting'' where $E$ is the set of edges of a graph $G=(V,E)$ with vertex set $V$, and $\mathcal{A}=V$ in the sense that when a Poisson clock at $v\in V$ rings, we select an edge from those incident to $v$.  This graph-based setting can be considered as a toy  model for neuronal reinforcement in the brain.   
Other authors \cite{BBCL15,CL14,Lima} consider a graph-based
incidence structure in which colours are vertices and each competing
set is the pair of endpoints of an edge.  Interchanging vertices and
edges identifies the two incidence structures on a cycle.  
Alves, Barros and Lima \cite{Alves25} study a related hypergraph model
in which \emph{every} $A\in \mc{A}$  reinforces one colour at each step.  They prove
almost-sure convergence to a deterministic point when the incidence map from $\R^E$ to $\R^\mathcal{A}$ 
is injective when restricted to  the plane $\{\sum_e x_e=0\}$,
and give a conditional
point-convergence result in the non-injective case.  
We expect the limiting behaviour to be the same as for our model when all $p_A$ are equal.  In fact we think that minor changes to some of our arguments will ``complete'' the non-injective case for their model.  Other classes of interacting urn models on graphs have been studied, see e.g.~\cite{BD}.

The behaviour of the WARM process very much depends on the reinforcement parameter $\alpha>0$.  Roughly speaking, there are 3 main regimes of interest:  $\alpha>1$ is the strong-reinforcement (or \emph{supercritical}) regime, $\alpha<1$ is the weak-reinforcement (or \emph{subcritical}) regime, and $\alpha=1$ is the linear-reinforcement (or \emph{critical}) regime.   
The setting of $\alpha>1$ has been studied relatively extensively  \cite{WARM1,whisker,HHK1,HHK2,HHK3}
with very rich behaviour observed.   Especially interesting in the graph setting is the case where the firing rates $\lambda_v$ are all equal to 1 (i.e.~vertices are chosen {\em uniformly} at random).   The setting of $\alpha<1$ \cite{CH} is relatively straightforward.  We will discuss these settings more in Section \ref{sec:discussion}.  In this paper we restrict our attention to the critical case, $\alpha=1$.  

\begin{example}\label{ex:fish}
\Startdef
Consider the incomplete fish graph (a square with two leaves attached at one vertex) and the fish graph (a square with a triangle attached at one vertex) with firing rates $\lambda=1$ at every vertex.  In the first case the two edges at the back of the head of the fish do not survive, while in the second case the edges connecting the tail to the head do not survive.  The limiting linear growth rates are depicted as follows (dashed lines indicate sublinear growth):
 
\begin{tikzpicture}[scale=1.5]
	\node[circle,fill=black,scale=.5,label=below:{$$}] (A) at (0,0) {};
	\node[circle,fill=black,scale=.5,label=below:{$$}] (B) at (1,1) {};
	\node[circle,fill=black,scale=.5,label=below:{$$}] (C) at (2,0) {};
	\node[circle,fill=black,scale=.5,label=below:{$$}] (D) at (1,-1) {};
	\node[circle,fill=black,scale=.5,label=below:{$$}] (E) at (3,1) {};
	\node[circle,fill=black,scale=.5,label=below:{$$}] (F) at (3,-1) {};
	\draw[thick] (B)--(A)--(D);
	\draw[thick] (E)--(C)--(F);
	\draw[thick,dashed] (B)--(C)--(D);
		\node[scale=3/4] at (0.4,0.7) {$3/2$};
				\node[scale=3/4] at (0.4,-0.7) {$3/2$};
	\node[scale=3/4] at (2.5,0.7) {$3/2$};
		\node[scale=3/4] at (2.5,-0.7) {$3/2$};

	\end{tikzpicture}
\hfill
\begin{tikzpicture}[scale=1.5]
	\node[circle,fill=black,scale=.5,label=below:{$$}] (A) at (0,0) {};
	\node[circle,fill=black,scale=.5,label=below:{$$}] (B) at (1,1) {};
	\node[circle,fill=black,scale=.5,label=below:{$$}] (C) at (2,0) {};
	\node[circle,fill=black,scale=.5,label=below:{$$}] (D) at (1,-1) {};
	\node[circle,fill=black,scale=.5,label=below:{$$}] (E) at (3,1) {};
	\node[circle,fill=black,scale=.5,label=below:{$$}] (F) at (3,-1) {};
	\draw[thick] (B)--(A)--(D)--(C)--(B);
	\draw[thick,dashed] (E)--(C)--(F);
	\draw[thick] (E)--(F);
		\node[scale=3/4] at (0.4,0.7) {$a$};
				\node[scale=3/4] at (0.4,-0.) {$2-a$};
	\node[scale=3/4] at (1.7,0.7) {$2-a$};
		\node[scale=3/4] at (1.5,-0.7) {$a$};
		\node[scale=3/4] at (3.25,0) {$2$};
	\end{tikzpicture}
\\
The limit is deterministic in the first case and random in the second.	
\Enddef
\end{example}

When $E$ is finite,  the probability of choosing the set $A$ of colours to compete at each time $n$ is
\[p_A:=\dfrac{\lambda_A}{\sum_{B\in \mathcal{A}}\lambda_B}>0, \quad A\in \mathcal{A}.\]
Let $X_e(n)=n^{-1}N_e(n)$ for $n\ge1$, and let
$\X(n)=(X_e(n))_{e\in E}$.  In the finite-system theorems, $\X$ denotes
the limit with this discrete-time normalization.  The corresponding
continuous-time limit is $(\sum_{B \in \mc{A}}\lambda_B)\X$.
For exact finite-time identities we also use
\[
 \bt_n=n+|E|,\qquad
 \widehat{\X}(n)=(N_e(n)/\bt_n)_{e\in E}\in\Delta,\quad n\ge0.
\]
Since $\X(n)=(\bt_n/n)\widehat{\X}(n)$, these two discrete-time sequences
have identical limits and accumulation points.

\subsection{Limiting behaviour}

  Let $\Delta=\{\x \in [0,1]^E:\sum_e x_e=1\}$ be the simplex of the probability (weight) distributions on the colours.  For $\x\in \Delta$ and an urn $A\in \mc{A}$, denote by $S_A$ the corresponding total proportion associated to the set $A$,  i.e.
\[
S_A(\x)=\sum_{e\in A}x_e, 
\]
and let 
  \[\Delta_{\text{reg}}=\{\x\in \Delta:S_A(\x)>0 \text{ for every }A \in \mc{A}\}.\]
    Since the set $A$ is chosen a proportion $p_A$ of the time, by the law of large numbers, we must have that $\liminf \sum_{e\in A}X_e(n)\ge p_A$.  In particular, all possible limit points $\X$ of 
$(\X(n))_{n\ge1}$ take values in $\Delta_{\text{reg}}$.  

Now, define 
$L:\Delta \to \R\cup\{-\infty\}$ 
by 
  \begin{align}
  L(\x)=\begin{cases}
  -\sum\limits_e x_e+\sum\limits_{A\in \mc{A}}p_A\log S_A(\x), &  \text{ if }  S_A(\x)>0 \,\,\forall A\in \mc{A},\\
  -\infty, & \text{ otherwise},
  \end{cases}
  \label{def:L}
\end{align}   
so that it is finite on $\Delta_{\reg}$; whenever needed, we will extend the function $L$ to $[0,+\infty)^{E}$ by the same formula. Then,
the function $L$ turns out to be a Lyapunov function for a certain deterministic flow that approximates the stochastic model and will be discussed in more detail later. Consider its global maximum on $\Delta$ and the set of points where this value is taken: 
\[
L_*=\max_{\bs{x}\in \Delta}L(\bs{x}), \quad  \mc{M}=\{\bs{x}\in \Delta:L(\bs{x})=L_*\}.
\]
Our first main result, Theorem~\ref{thm:main} below, claims that almost surely the proportions of colours converge to one of the maxima of the function $L$, that is, to a point of~$\mc{M}$. Prior to stating this result, let us describe the geometric properties of the set $\mc{M}$.  
The fixed-urn-sum description is also discussed in
\cite[Section 2.2]{Chen2023}; related affine equilibrium geometry appears
in \cite[Section 3]{Alves25}.  We give its proof below.

It turns out that the set $\mc{M}$ is an affine polytope, that is the intersection of the set of points of $\Delta$ with some affine subspace. 
Let $R_*$ be the affine subspace of $\R^E$ that is spanned by the points of $\mc{M}$:
\begin{equation}
\label{R*}
R_* :=\mathrm{aff}(\mc{M}) = \left\{ \sum_e t_e \bs{x}_{(e)} \mid \forall e\in E \quad  \bs{x}_{(e)}\in \mc{M} \quad \text{ and } \sum_e t_e=1 \right\}.
\end{equation}
Consider also the \emph{relative interior} $\ri(\mc{M})$ (that is, the set of its interior points as a subset of $R_*$), as well as a natural prediction for the set of possibly surviving colours: let
\begin{equation}
I_*=\cup_{\bs{x}\in \mc{M}}\supp \bs{x}  \label{I*}
\end{equation}
where $\supp \bs{x}=\{e\in E:x_e>0\}$.  Then, the following statement holds.

\begin{lemma}[Geometric description of maxima]
\label{lem:s*}
For finite $E$, the set of maxima $\mc{M}$ is nonempty, and one has 
\begin{equation}\label{eq:M-eq-R-*}
\mc{M}=\Delta \cap R_*,
\end{equation}
and for every $\bs{x}\in \ri(\mc{M})$, one has $\supp \bs{x} = I_*$. 
Finally, there exists $\bs{s}^*=(s^*_A)_{A\in \mc{A}}$ such that for every $\x\in \mc{M}$ and $A\in \mc{A}$, 
\begin{equation}\label{eq:R-*-S}
S_A(\x)=s^*_A.
\end{equation}
\end{lemma}
The last conclusion of the lemma motivates the introduction of another subspace, 
\begin{equation}\label{eq:R-prime}
R'_*:=\Big\{\x \in \R^{E} \mid \sum_e x_e=1, \quad \forall A\in \mc{A}\quad  S_A(\x)=s_A^*\Big\}.
\end{equation}
As the function $L$ is defined using only the sum $\sum_e x_e$ and the values $S_A(\x)$, it is immediate to see that 
\begin{equation}\label{eq:M-via-R-prime}
\mc{M} = \Delta \cap R'_*.
\end{equation}

Our first main result is the following theorem.
\begin{theorem}
\label{thm:main}
For finite $E$, almost surely the following hold:
\begin{enumerate}
 \item The limit $\bs{X}=\lim_{n \to \infty}\bs{X}(n)$ exists and $\bs{X}\in \mc{M}$.
 \item\label{i:supp-limit} 
 $ \supp \bs{X}=I_*$ and $\bs{X}\in\ri(\mc{M})$.
\end{enumerate}
\end{theorem}

Moreover, the limit $\X$ is indeed distributed ``everywhere over the polytope $\mc{M}$''. Namely, the following holds. 
\begin{theorem}\label{thm:ac}
The distribution of $\bs{X}$ on $\ri(\mc{M})$ is absolutely continuous with positive density with respect to the Lebesgue measure on the affine space $R_*$.
\end{theorem}
\begin{remark}
As one will see from the proof, the law of $\X$ can be described explicitly, using a generalisation of Rubin's construction; see Section~\ref{sec:finite_rubin} for details. In a particular case this is manifested in Theorem~\ref{thm:cycle} below.
\end{remark}
Note that the space $R_*$ is zero-dimensional if and only if the set $\mc{M}$ consists of a single point, so in this case the conclusion of Theorem~\ref{thm:ac} means the convergence of $\bs{X}(n)$ to a deterministic limit.

Fixing $E$, $\mc{A}$ and $(p_A)_{A\in \mc{A}}$ determines the set $I_*$.   We define the $I_*$-\emph{restricted process} by removing the other colours from $E$. More precisely, the $I_*$ restricted process has colour set $E'=I_*$, subsets $\mc{A}'=\{A\cap I_*:A \in \mc{A}\}$, and probabilities 
\[p_{A'}=\sum\limits_{\substack{A\in \mc{A}:\\ A\cap I^*=A'}}p_A.\]
The $I_*$ restricted process cannot reinforce colours in $E\setminus I_*$, while \emph{every} colour is reinforced infinitely often in the original process (see Lemma~\ref{l:reinforced} below). 
Nevertheless, the laws of the limiting proportions $\bs{X}$ of the two processes are identical. 
\begin{theorem}
\label{thm:subgraphs}
Fix $E$, $\mc{A}$, and $(p_A)_{A\in \mc{A}}$.  Then the limit $\bs{X}$ of this process and the limit $\bs{X}'$ of the corresponding $I_*$-restricted process have the same distribution, i.e.~$\bs{X}\ed\bs{X}'$.
\end{theorem}

Theorems~\ref{thm:main} and~\ref{thm:ac} immediately imply the following conclusions. 
\begin{corollary}
The support $\supp \bs{X}$ of the limit  is deterministic (as it is almost surely equal to $I_*$). 
Also, a colour $e$ belongs to $I_*$ if and only if 
\begin{equation}\label{eq:intro_support_test}
\exists \x\in \Delta : \quad x_e>0, \quad   \forall  A\in\mc{A} \quad S_A(\x)=s_A^*.
\end{equation}
\end{corollary}

For $\x\in \Delta_{\text{reg}}$, consider the ``probabilities'' of reinforcing each particular colour $e$ if the current proportions are $\x$; it is easy to see that such a probability is given by $x_e\cdot r_e(\x)$, where 
\begin{equation}\label{eq:def-r-e}
r_e(\x):=\sum_{A \ni e}\frac{p_A}{S_A(\x)}.
\end{equation}

The consideration of the reinforcement probabilities~\eqref{eq:def-r-e} motivates the definition of the ``stochastically averaged'' vector field; namely,
we let a vector field $\bs{F}$ (not defined when any $S_A(\cdot)=0$) be given coordinatewise by 
\begin{equation}
F_e(\x):=x_e(r_e(\x)-1).\label{Fedef}
\end{equation}
A vector $\x \in \Delta_{\text{reg}}$  is said to be an \emph{equilibrium} if $F(\x)=0$.  It is immediate that $\x\in \Delta_{\text{reg}}$ is an equilibrium if and only if $r_e(\x)=1$ for every $e$ such that $x_e\ne 0$.  It is known that~$L$ is a Lyapunov function for this vector field; it follows (see Section~\ref{sec:discussion} below) from a gradient-like description for the averaged flow:  
\[
F_e(\x) = x_e \cdot \frac{\partial L}{\partial x_e}.
\]

Although any point of the maximising set $\mc{M}$ is an equilibrium, the converse is not true (there are equilibria with $x_e=0$ for some $e$ that are not maximisers). The next set of conclusions are devoted to describing the set and behaviour of \emph{fully supported equilibria}. Namely, let $\F$ be the set of equilibria $\x$ such that $x_e>0$ for every $e\in E$.  Then, from Theorem \ref{thm:main} we have the following.
\begin{corollary}
\label{cor:F}
Fix finite $E$ and $\mc{A},\pa$.
\begin{itemize}
\item[(0)] $\F=\varnothing$ if and only if there exists $e\in E$ with $X_e=0$ almost surely.
\item[(1)] $|\F|=1$ if and only if the limit $\X$ is deterministic and $X_e>0$ for every $e\in E$ (in this case it is a.s.~the unique element of $\F$).
\item[(2)] $|\F|\ge 2$ if and only if $\X$ is random and $X_e>0$ for every $e\in E$ almost surely. In this case the limit is absolutely continuous with respect to the Lebesgue measure on $R_*$, and in particular, the distribution of each coordinate $X_e$ is either absolutely continuous, or non-random (the latter happens if and only if the coordinate $x_e$ is constant on $R_*$).
\end{itemize}
\end{corollary}

The conclusion of Theorem~\ref{thm:ac}, as well as the last conclusion of Corollary~\ref{cor:F}, builds upon study of the vector space that is tangent to the affine space~\eqref{eq:R-prime}. Let $\Ma=(M_{A,e})_{A \in \mc{A}, e \in E}$ 
be the colours-to-urns adjacency matrix; in other words, the matrix
\[(M)_{A,e}=\indic{e \in A}\]
 of the map from $\R^{E}$ to $\R^{\mc{A}}$ that associates to a vector $\x$ the vector $(S_A(\x))_{A\in\mc{A}}$.
 
\begin{definition}\label{def:dependence}
A vector of coefficients $\bs{c}$, such that $\sum_{e\in E} c_e=0$ and $\Ma\bs{c}=\bs{0}$ (i.e.~$\sum_{e\in A}c_e=0$ for every $A\in \mc{A}$), is called a \emph{dependence vector}. Additionally, if $\supp \bs{c}\subset I_*$, we call~$\bs{c}$ a \emph{strong dependence vector}.
\end{definition}
Denote additionally by $\tMa$ the matrix that is obtained from $\Ma$ by adding a row of ones (as if creating an additional urn containing all the colours). Then, the conditions for a dependence vector in Definition~\ref{def:dependence} above can be reformulated as $\tMa \bs{c}=\bs{0}$, or, equivalently, $\bs{c}\in \ker \tMa$.

\begin{lemma}\label{r:Vs}
The dependence vectors form a vector space, and this space is exactly the one formed from differences between elements of the affine space~$R_*'$. Similarly, strong dependence vectors form a vector space, associated to the affine space~$R_*$
\end{lemma}
The straightforward proof of Lemma \ref{r:Vs} is postponed until Section~\ref{sec:finite_geometry}.
We denote the vector spaces of dependence vectors and of strong dependence vectors by $\Vsp$ and $\Vs$ respectively.

\begin{remark}
\Startdef The notion of an equilibrium depends on the exact values of~$\pa$, while the 
notion of 
dependence vector only depends on the set of urns $\mc{A}$ (i.e.~on the collection of $A\subset E$ for which $p_A>0$).
\Enddef
\end{remark}

Generalising Corollary~\ref{cor:F}, we have the following.

\begin{theorem}\label{thm:main2}
Fix finite $E$ and $\mc{A},\pa$.
\begin{enumerate}
\item[(1)] The coordinate $X_e$ has an absolutely continuous distribution
if and only if there exists a strong dependence vector $\bs{c}$, such that
\begin{equation}\label{eq:c-vec}
 c_e\ne0. 
 \end{equation}
If there is no such vector, then $X_e$ is deterministic.
\item[(2)] The whole vector $\X$ is deterministic if and only if
$\mc{M}$ consists of a single point; equivalently, if and only if the columns of $\tMa$ restricted
to $I_*$ are independent.  In general,
\[
 \dim\mc{M}=|I_*|-\mathrm{rank}(\tMai),
\]
where $\tMai$ is the submatrix formed by the columns corresponding to $e\in I_*$.
\end{enumerate}
\end{theorem}
The conditions of the first conclusion can be illustrated by the following two examples: 
\begin{example}
Take $E=\{1,2,3\}$,  $\mc{A}=\{A,B\}$, where $A=\{1,2\}$ and $B=\{3\}$. Then with probabilities $p_A$ and $p_B=1-p_A$ we are reinforcing respectively either one of the colours $\{1,2\}$, forming a classical Polya urn, or the colour~$3$. Then the dependence vectors are proportional to $\bs{c}=(1,-1,0)$, so the third coordinate always vanishes, corresponding to the fact that the limit weight~$X_3=p_B$ is deterministic, while the laws of $X_1$ and $X_2$ are absolutely continuous.
\end{example}

\begin{example}
For the ``incomplete fish'' graph in Example~\ref{ex:fish}, there is a dependence vector $\bs{c}=(1,-1,1,-1,0,0)$, where the first four coordinates correspond to the 4-cycle forming the ``body'' of the fish, and the two others to its ``tail''. However, the limit $\bs{X}$ is deterministic, as two of the nonzero coordinates of $\bs{c}$ correspond to the vanishing colours in the ``body'', and hence $\bs{c}$ is not a strong dependence vector.
\end{example}

\subsection{Graph-based models}

If $G=(V,E)$ is a finite graph we let $E_v$ denote the set of edges incident to a vertex $v$, so that 
\[
S_v(\x)=S_{E_v}(\x)=\sum_{e\in E_v}x_e. 
\]
If $G$ is bipartite, let $\pi(v)$  denote the set of vertices with the same parity as $v$ and   $p_{[\pi(v)]}=\sum_{u\in \pi(v)}p_{E_u}$ the probability of selecting a vertex of the same parity as $v$.  
In the graph setting the urns are indexed by vertices, so
$p_{E_v}=\lambda_v/\sum_{u\in V}\lambda_u$.  
\begin{theorem}
\label{thm:graphs}
Let $G=(V,E)$ be a finite connected graph.  
\begin{enumerate}
\item[(i)] If $G$ is bipartite then $\x\in \F$ if and only if $x_e>0$ for each $e \in E$ and $\x$ solves the set of linear equations $S_v(\x)=\dfrac{p_{E_v}}{p_{[\pi(v)]}}$.
\item[(ii)] If $G$ is non-bipartite then $\x\in \F$ if and only if $x_e>0$ for each $e \in E$ and $\x$ solves the set of linear equations $S_v(\x)=2p_{E_v}$.  
\end{enumerate}
\end{theorem}
Theorem \ref{thm:graphs} gives an explicitly checkable criterion for when every edge survives in a finite graph. E.g.~we have the following elementary consequence of Theorem \ref{thm:graphs}(ii) in the case of uniform vertex selection.
\begin{corollary}
\label{cor:nonbi_no_leaves}
Let $G$ be a (finite, connected) non-bipartite graph and let $p_{E_v}=1/|V|$ for each vertex $v\in V$.  If $G$ contains a leaf then $\F=\varnothing$.
\end{corollary}
Corollary \ref{cor:nonbi_no_leaves} does not hold for bipartite graphs.
Let $\ell(G)$ denote the maximal number of leaves neighbouring any single vertex in $G$.  For a bipartite graph, let $n_1$ and $n_2$ denote the number of odd (resp.~even) vertices.  The following Corollary of Theorem \ref{thm:graphs} implies e.g.~that for uniform vertex selection probabilities on a non-trivial tree graph, the whole tree can only survive if all leaves are of the same parity.
\begin{corollary}
\label{cor:bipartite_uniform}
Let $G$ be a (finite, connected) bipartite graph containing more than one edge, and let $p_{E_v}=1/|V|$ for each vertex $v\in V$.  If $\F\ne \varnothing$ then all leaves of $G$ have the same (without loss of generality, odd) parity.  Moreover, if $\F\ne \varnothing$ then either $G$ is a star graph or  $\ell(G)< n_1/n_2$.
\end{corollary}

We next turn to explicit graph examples, beginning with intervals and cycles,  motivated
by $\Z$ and $\Z_+$.
\begin{theorem}[Intervals]
	\label{thm:intervals}
	Let  $n\in \N$.  On the interval $G=[0,n]$ (with edges inheriting the label of their right endvertex) with $\lambda_v=1$ for all $v$:
	\begin{itemize}
		\item[(i)] if $n=2m+1$ is odd then almost surely 	
\[(N_e(t)/t)_{e\in[2m+1]}\longrightarrow(2,0,2,0,\ldots,0,2).\]
		\item[(ii)] if $n=2m$ is even then almost surely 
\[(N_e(t)/t)_{e\in[2m]}\longrightarrow\frac{2m+1}{m(m+1)}(m,1,m-1,2,\ldots,m-1,1,m).\]
	\end{itemize}
\end{theorem}
Generalisations of Theorem \ref{thm:intervals} (involving changing rates at endpoints) can be used to prove the following, our first result on an infinite graph. 
\begin{theorem}[$\Z_+$]
	\label{thm:Z+_gen}
Let $G=\Z_+$ and let $\lambda_0=\beta\in (0,1)$ and $\lambda_v=1$ for $v>0$.  Then (labelling edges according to their right endvertex)
\begin{align}
\lim_{t \to \infty}
\frac{N_e(t)}{t}
=\begin{cases}
2\beta, & \text{ if $e$ is odd}\\
2(1-\beta), & \text{ if $e$ is even.}
\end{cases}
\end{align}
In particular, if $\beta=1/2$ then the limit is constant.
\end{theorem}

To describe the limit behaviour for the cycle graphs, let us introduce some notation. Let $U_j$ be i.i.d. random variables, uniformly distributed on~$[0,1]$, let $\Xi_j = \log \frac{U_j}{1-U_j}$, and define $Y_k$ to be the arithmetic mean of $\Xi_i$: 
\[
Y_k=\frac{1}{k}\sum_{i=1}^k\Xi_i.
\] 

Let $X_e^{\sss(m)}$ denote the limiting discrete-time proportion of time that edge $e$ is selected, in a cycle with $m$ edges and uniform vertex selection (as induced by
$\lambda_v=1$).  Note that by transitivity, the law of this quantity does not depend on $e$.
\begin{theorem}[Cycles]
\label{thm:cycle}
$\,$
\begin{itemize}
\item[(i)] For odd cycles $X^{\sss(2k+1)}_e=1/(2k+1)$ a.s.
\item[(ii)] For even cycles $X^{\sss(2k)}_e$ satisfies 
\[\log\Big(\frac{X^{\sss(2k)}_e}{k^{-1}-X^{\sss(2k)}_e}\Big)\sim Y_k.\]
In particular, the distribution of $X_e^{(2k)}$ is asymptotically normal as $k\to\infty$.
\end{itemize}
\end{theorem}

\begin{remark}
\Startdef
It follows from Theorem \ref{thm:cycle}(ii) that 
\[X_e^{\sss(2k)}\sim \frac{e^{Y_k}}{k(1+e^{Y_k})}.\]
Writing $X_{e,\lambda}^{\sss(m)}$ for the continuous-time
linear growth rate when each vertex fires at rate $\lambda$, we have $X^{\sss(m)}_{e,\lambda}=m\lambda X_e^{\sss(m)}$.  Therefore $X^{\sss(2k+1)}_{e,1}=1$ for every $k$, and  $X^{\sss(2k)}_{e,1}\cdist 1$ as $k \to \infty$.
\Enddef
\end{remark}
Based on the results for intervals and cycles we make the following conjectures. 

\begin{conjecture}
\label{conj:Z}
For the WARM on $\Z$ with $\lambda=1$,  $X_e=1$ a.s.
\end{conjecture}
We conjecture that the behaviour in higher dimensions is completely different.

\begin{conjecture}
\label{conj:Zd}
Let $d\ge 2$.  For the WARM on $\Z^d$ with $\lambda=1$,  $X_e$ exists a.s.~and has a continuous distribution supported on $[0,2]$. 
\end{conjecture}

\begin{remark}
\Startdef
As this manuscript was being completed we prompted ChatGPT to work on Conjectures \ref{conj:Z} and \ref{conj:Zd}, and fed it a draft of this document and the MSc Thesis of David Chen at U.~Melbourne~\cite{Chen2023}. ChatGPT claimed a proof of Conjecture \ref{conj:Z}, as well as a proof of Conjecture~\ref{conj:Zd} but with $L^p$ convergence instead of a.s.~convergence. At the time of writing we have not checked these proofs, and we decided against addressing them in this text.
\Enddef
\end{remark}

\subsection{Discussion}
\label{sec:discussion}
\subsubsection{Lyapunov function and gradient-like averaged flow}
In this section (and only this section) we allow the parameter $\alpha\ne 1$ and set $S_A(\x)=\sum_{e\in A}x_e^\alpha$.  
One can approximate the dynamics of the stochastic process by the (``averaged'') flow induced by the vector field $\bs{F}$ (but now with arbitrary $\alpha>0$), i.e.
\begin{align}
\label{flow1} \dot{x}_e:=-x_e+\sum_{A \ni e}p_A\frac{x_e^\alpha}{S_A(\x)}, \qquad e\in E.
\end{align}
It is shown in \cite{WARM1} that 
\[
 L(\x)=-\sum_e x_e+\frac1\alpha\sum_{A\in\mc{A}}p_A\log S_A(\x)
\]
is a strict Lyapunov function for this flow in the positive orthant~$(0,+\infty)^{E}=\{\x \mid \forall e \quad x_e> 0\}$. Namely, one has
\begin{equation}
 F_e=x_e\frac{\partial L}{\partial x_e},\qquad 
 \frac{dL}{dt}=\sum_ex_e\left(\frac{\partial L}{\partial x_e}\right)^2\ge0,
\end{equation}
and the equality in the right hand side takes place only at the points $\x$ that are equilibria of~$\bs{F}$.

Moreover, the change of variables $y_e=2\sqrt{x_e}$ transforms this gradient-like flow into an exactly gradient one (with the same function $L$). A caveat here is that this change of variables is not a diffeomorphism on the boundaries  $x_e=0$, where one (or more) of the colours $e$ vanishes. Due to this, applying directly known results for stochastic approximations for gradient flows becomes technically complicated.

\subsubsection{Supercritical case $\alpha>1$}

The setting of $\alpha>1$ was considered in \cite{WARM1,whisker,HHK1,HHK2,HHK3} on both finite and infinite graphs, with very rich $\alpha$-dependent behaviour observed. For finite graphs and $\alpha>1$, the weights of all infinitely reinforced colours stay bounded away from~$0$, allowing one to remove the boundary difficulty. Using general results for a stochastic approximation for a gradient flow~\cite{Tadic1}, in this case an almost sure convergence to an equilibrium was established in \cite{HHK2}  by checking the technical assumptions for these results to be applicable.  For infinite graphs there are interesting percolation questions (and some answers) for the set of edges whose counts grow linearly, see \cite{HHK1, HHK3} for example.

\subsubsection{Subcritical case $\alpha<1$}

In the subcritical case $\alpha<1$, for finite $E$ there is a unique maximiser of the Lyapunov function (that is in this case strictly concave), and this maximiser is the deterministic limit. It has been proved in \cite{CH} and \cite{Qin} that for (countable) graphs of bounded degree there is also a deterministic limit.

\subsubsection{Critical case $\alpha=1$}\label{s:critical}

In the critical case $\alpha=1$, that is the setting of the present paper, for a finite graph special subclasses were treated in \cite{CL14,Lima}.  The update rule in~\cite{Alves25} \emph{adds one ball for every} $A\in \mc{A}$,
whereas ours chooses one ball from one set. Their Theorem~1.1 proves convergence when
the incidence map is injective on the simplex tangent space; Theorem~1.2 therein
proves convergence of the weights conditionally on the event that the sequence of weights does not accumulate to the
boundary of the simplex~$\Delta$.  Note that uniform probabilities (i.e.~$p_A=1/|\mc{A}|$) for our setting give 
the same averaged vector field after normalisation, but the stochastic update laws differ.

A general obstacle is that in the case $\alpha=1$, the set of equilibria can (and, unless it is a single point, does) accumulate to the boundaries of $\Delta$. Thus applying general results for a stochastic approximation for a gradient flow from~\cite{Tadic1} (and checking the assumptions) is quite technical. However, though the ideas of the present paper are inspired by comparing to the averaged gradient-like flow, the proofs do not require stochastic approximation, instead relying directly on  supermartingale and martingale arguments.  
Also, we utilise a variant of Rubin's construction.  The latter allows one to obtain an explicit form (see \eqref{eq:X-from-eta-e} below) for the limit distribution $\bs{X}$ for the case of finite graphs, in particular, proving the distribution and absolute continuity asserted in Theorems~\ref{thm:main} and~\ref{thm:ac} and establishing the asymptotic normality for the case of an even length cycle in Theorem~\ref{thm:cycle}. 

\subsection*{AI use disclosure}
We prompted AI to draft computations verifying non-convergence to unstable equilibria.  Instead it bypassed stochastic gradient flow altogether and produced a proof based on supermartingale arguments.  A version of this argument appears in Section \ref{sec:super}.  We also used ChatGPT to check the penultimate  version of the document for typos.

\subsection*{Organisation}
Lemmas \ref{lem:s*} and \ref{r:Vs} are proved in Section \ref{sec:finite_geometry}.
 Section \ref{sec:thm_main_setup} introduces several martingales and supermartingales required for the proof of Theorem \ref{thm:main} and the proof of that Theorem appears in Section \ref{s:proofs}. Section \ref{sec:finite_rubin} introduces a variant of Rubin's construction and  Theorem~\ref{thm:graphs} is proved in Section \ref{sec:thm_graphs_proof}.
Theorems \ref{thm:intervals} and \ref{thm:cycle} are proved in Section 
\ref{sec:intervals_cycles}.  Theorem \ref{thm:Z+_gen} is proved in Section \ref{sec:Z+}.  Corollary \ref{cor:bipartite_uniform} is proved in Section  \ref{sec:examples}, where various examples are also presented.

\section{Maximizing set as a polytope}
\label{sec:finite_geometry}
Until further notice we are working with finite $E$, and hence with discrete-time processes.
\begin{proof}[Proof of Lemma \ref{lem:s*}]
Equipping the set $\R \cup \{-\infty\}$ with a natural topology, it is easy to see that the map $L$ is a continuous map from $\Delta$ to it (as it is true for each of the summands in~\eqref{def:L}). Hence, it attains its (finite) maximum~$L_*$.

Now, for any two points $\bs{x},\bs{y}\in\Delta_{\reg}$ the restriction of $L$ to the line $\ell_{\x\y}:=\{t\bs{x}+(1-t)\bs{y}\}$ is equal to 
\[
L(t\x + (1-t)\y)= -1 + \sum_A p_A \log (t S_A(\bs{x})+ (1-t) S_A(\bs{y})).
\]
The logarithm is a strictly concave function, hence such a restriction is either constant (if for all urns $A$ one has $S_A(\bs{x})=S_A(\bs{y})$), or it is strictly concave as a function of~$t$. In particular, if both $\bs{x},\bs{y}\in \mc{M}$ are maximisers of $L$, then the restriction should be constant (a strictly concave function cannot attain its maximal value in two different points), and hence for every urn $A$ one has $S_A(\bs{x})=S_A(\bs{y})$.
Thus, the affine functions $S_A$ are constant when restricted to the affine space $R_*$. This implies the conclusion~\eqref{eq:R-*-S} of the lemma. 

Also,  as the restrictions of the sums $S_A(\x)$ on the affine space $R_*$ are constant, so is the restriction of $L$ on $R_*\cap \Delta$, thus implying $R_*\cap \Delta\subset \mc{M}$. The inclusion in the other direction is automatic, as $\mc{M}\subset R_*$; it proves the conclusion~\eqref{eq:M-eq-R-*}. Finally, for each colour $e\in E$ the corresponding coordinate~$x_e$ is a non-negative affine function on the affine polytope $\mc{M}= \Delta\cap R_*$, and thus is either identically equal to zero, or strictly positive at every point in the relative interior $\ri(\mc{M})$. This implies the equality $I_*=\supp \x$ for all $x\in \ri(\mc{M})$, thus concluding the proof.
\end{proof}

Let us now pass to the description of the maximising set $\mc{M}$ and its properties.
With $s^*_A$ as in Lemma \ref{lem:s*} set 
\begin{equation}
r^*_e=\sum_{A\ni e}\frac{p_A}{s^*_A}.
\end{equation}
The following will often give us a simple way to show that certain colours do not survive.

\begin{lemma}\label{lem:rr*}
The following assertions hold:
\begin{enumerate}
\item[(i)] For $\x\in\Delta_{\mathrm{reg}}$, the following are equivalent:
\begin{enumerate}
\item[(a)] $\x\in\mc{M}$;
\item[(b)] $r_e(\x)\le1$ for every $e\in E$; and
\item[(c)] $\x$ is an equilibrium with $r_e(\x)\le1$ at every zero coordinate.\end{enumerate}
\item[(ii)] $r_e^*\le1$ for all $e$, and $r_e^*=1$ on $I_*$.
\end{enumerate}
\end{lemma}
\begin{proof}
Recall that the definition \eqref{def:L} extends smoothly to the set 
\[
[0,+\infty)^E \cap \{\x:S_A(\x)>0 \text{ for every }A\}.
\]
Note first that the function $L$ on this set can attain its maximal value only at the points from $\Delta_{\text{reg}}$. Indeed, on restriction on any ray $\{c\x \mid c\in (0,+\infty)\}$, where $x\in\Delta_{\text{reg}}$, one has 
\[
L(c\x) - L(\x) = - (c-1)\cdot \sum_{e\in E} x_e + \sum_{A} p_A \cdot \log c = (\log c)-(c-1) \le 0
\]
with a strict inequality for any $c\neq 1$. Hence, at any point $c\x$ with the sum of coordinates $c\neq 1$ the value of $L$ is strictly less than the maximal one.

Now, from an explicit computation we have 
\[
 \frac{\partial L}{\partial x_e}=r_e(\x)-1,
 \qquad \sum_e x_er_e(\x)=\sum_Ap_A=1.
\]
At a maximizer, $ \frac{\partial L}{\partial x_e}$ cannot be positive,
whence $\x\in \mc{M}$ implies that $r_e(\x)\le 1$ for every $e$. 
 
Conversely, if all $r_e(\x)\le1$, concavity of $L$ gives for
$\bs{y}\in\Delta_{\text{reg}}$,
\begin{align*}
 L(\bs{y})-L(\x)
 &\le \sum_e   \left. \frac{\partial L}{\partial x_e}\right|_{\x} (y_e-x_e) = \sum_e(r_e(\x)-1)(y_e-x_e).
 \end{align*}
Using the definition of $r_e(\x)$ and switching the order of summation we have
\begin{equation}
\sum_e x_e r_e(\x)=
\sum_A\frac{p_A}{S_A(\x)}\sum_{e\in A}x_e=\sum_Ap_A=1.\label{meow1}
\end{equation}
So $\sum_e x_e (r_e(\x)-1)=0$ and 
\[L(\y)-L(\x)\le \sum_e y_e(r_e(\x)-1)\le 0,\]
Thus $\x\in \mc{M}$.  This shows that (a) and (b) are equivalent.

Finally, recall that $\x \in \Delta_{\text{reg}}$ is an equilibrium if and only if for every $e$ such that $x_e> 0$, $r_e(\x)=1$.  So equivalence of  (b) and (c) is immediate. 

For (ii), by Lemma \ref{lem:s*} for any $\x\in \mc{M}$, $r_e(\x)=r_e^*$.  By (i)(b) $r_e(\x)\le 1$ for every $e$, and by (i)(c) $\x$ is an equilibrium so $r_e(\x)=1$ for every $e$ with $x_e>0$.   This completes the proof.
\end{proof}

\begin{proof}[Proof of Lemma~\ref{r:Vs}]

Indeed,  if 
$\bs{a}, \bs{b}\in R'_*$ then letting $\bs{c}=\bs{b}-\bs{a}$ we have for $A \in \mc{A}$, 
\[\sum_{e\in E}c_e=\sum_{e\in E}(b_e-a_e)=1-1=0, \qquad \sum_{e\in A}c_e=s^*_A-s^*_A=0.\]
Vice versa, if $\bs{c}$ is a dependence vector and $\bs{a}\in R'_*$, then $\bs{b}:=\bs{a}+\bs{c}\in R'_*$.

Now, $\mc{M}\subset R'_*$ implies $R_*=\mathrm{aff}(\mc{M})\subset R'_*$, and thus the same inclusion holds for the associated tangent vector spaces. Next, for any colour $e\notin I_*$, one has $x_e=0$ for any $\x\in \mc{M}$, and thus for any affine combination $\bs{a}$ of such points. Hence, for any $\bs{a},\bs{b}\in R_*$ their difference $\bs{c}=\bs{a}-\bs{b}$ satisfies $c_e=0$ for any $e\notin I_*$. Thus, any vector from the tangent space to $R_*$ is a strong dependence vector.

Finally, to show the inclusion in the opposite direction: let $\bs{c}$ be a strong dependence vector. Take a point $\bs{a}\in \ri(\mc{M})\subset R_*$; by Lemma~\ref{lem:s*} for all $e\in I_*$ one has $a_e>0$. Consider a family of points $\bs{b}^{(\eps)}=\bs{a}+\eps \bs{c}$, depending on $\eps>0$. Let us show that for all sufficiently small $\eps>0$, one has $b^{(\eps)}\in \mc{M}$. Indeed, $b^{(\eps)}_e=a_e+\eps c_e \ge 0$ for all $e\in E$. Indeed, for $e\in I_*$ it follows from $a_e>0$, while for $e\notin I_*$ both $a_e$ and $c_e$ are equal to~$0$. 
On the other hand, $c$ is a dependence vector, hence from its definition 
\[
\sum_{e\in E} b^{(\eps)}_e=\sum_{e\in E} (a_e + \eps c_e) =\sum_{e\in E} a_e=1,
\]
and for any $A\in \mathcal{A}$,
\[
\sum_{e\in A} b^{(\eps)}_e=\sum_{e\in A} (a_e + \eps c_e) =\sum_{e\in A} a_e=s_A^*;
\]
thus $L(\bs{b}^{(\eps)})=L(\bs{a})$, implying the desired $b^{(\eps)}\in \mc{M}$. As $\bs{a}+\eps \bs{c}\in \mc{M}$ for all sufficiently small $\eps>0$, the vector $\bs{c}$ belongs to the tangent space to $R_*$; this concludes the proof.
\end{proof}

\section{Logarithmic coordinates, (super)martin\-gale arguments and proof of Theorem~\ref{thm:main}}

\label{sec:thm_main_setup}
We start with initial counts $N_e(0)=1$ for all $e$.  It is straightforward to adapt the proofs to generic positive initial counts.

\subsection{Harmonic sums martingales}

For every dependence vector $\bs{c}$, the linear combination $\sum_e c_e \log x_e$ is a first integral of the averaged flow~\eqref{Fedef}. Indeed, along this flow one has
\begin{align}
\frac{d}{dt} (\log x_e) = r_e(\x) -1 = -1 + \sum_{A\ni e} \frac{p_A}{S_A(\x)}; \label{ddtlogx}
\end{align}
multiplying by $c_e$ and interchanging the summation over $A$ and over $e$ provides 
\begin{equation}\label{eq:log-const}
\frac{d}{dt} (\sum_e c_ e\log x_e) = -\sum_{e\in E} c_e + \sum_{A} \frac{p_A}{S_A(\x)} \sum_{e\in A} c_e =0.
\end{equation}

It turns out that there is a stochastic version of the invariance~\eqref{eq:log-const}.
In order to introduce it, consider the harmonic sums (with an empty sum equal to 0)
\begin{equation}
\label{Hdef}
H(m)=\sum_{j=1}^{m-1}\frac{1}{j}, \quad m \in \N.
\end{equation}
Then, 
\begin{equation}\label{eq:H-log}
H(m)=\log m + \gamma + o(1)  \quad\text{as } m\to\infty,
\end{equation}
where $\gamma$ is Euler's constant. We replace the linear combination of logarithms $\log x_e$ in \eqref{eq:log-const} 
by an analogous linear combination of $H(N_e)$'s, defining
\begin{equation}\label{eq:eta-def}
 \eta^{\bs{c}}_{n}=\sum_e c_e H(N_e(n)), \quad n \ge 0
\end{equation}
(note that $\eta^{\bs{c}}_0=0$).  
Let $\mf{A}_k$ denote the $k$-th subset/urn from which we are choosing a  colour, and let $\mf{C}_k\in \mf{A}_k$ be the $k$-th colour chosen.  Recall that $N_e(0)=1$ for every $e$, and let 
$\mc{F}_n=\sigma(\mf{A}_k, \mf{C}_k, k\le n)$.  Then, $N_e(n)$ is $\mc{F}_n$-measurable.
The following proposition holds; we will postpone its proof to Section~\ref{s:proofs}.
\begin{proposition}[Dependence martingales]\label{prop:finite_cycle}
Let $\bs{c}$ be a dependence vector. Then $(\eta^{\bs{c}}_{n})$
is an $L^2$-bounded martingale with respect to $(\mc{F}_n)$, hence the limit
\[
\eta^{\bs{c}}_{\infty} = \lim_{n\to\infty} \eta^{\bs{c}}_{n},
\]
exists 
almost surely and in $L^2$. Moreover, if 
$\bs{x}$ is an accumulation point of the sequence $\bs{X}(n)$ and $x_e>0$ for all $e$ such that $c_e\neq0$, then
\begin{equation}\label{eq:c-X-limit}
\eta^{\bs{c}}_{\infty} = \sum_{e: \, c_e\neq 0} c_e \log x_e.
\end{equation}
\end{proposition}

We shall see below that the values $\sum_e c_ e\log x_e$ for different dependence vectors $\bs{c}$ allow one to distinguish points of $\mc{M}$. If we knew that all accumulation points of $\bs{X}(n)$ were in $\mc{M}$ this would allow us to conclude that the limit exists (i.e.~is a single (random) point in $\mc{M}$).  
Originally, we planned to use stochastic gradient flow type estimates (e.g.~\cite{Tadic1}) to ensure an almost sure convergence to an equilibrium, and to exclude the possibility of convergence to (unstable) equilibria that do not belong to~$\mc{M}$. Due to the non-smoothness of the change of coordinates $y_e=2\sqrt{x_e}$ at the boundaries $x_e=0$, the argument was becoming quite  technical.  We therefore  delegated the task of drafting such computations to ChatGPT; to our surprise, instead of technical computations, the prompt returned a version of the following supermartingale argument. 

\subsection{Supermartingale argument}
\label{sec:super}
This section contains a version of a  supermartingale argument that was suggested by ChatGPT.  In the urns literature the reference \cite{CL14} uses related arguments but for the deterministic vector field (see e.g.~equations (3.2)--(3.3) therein), and this has been utilised again in~\cite[Lemma~3.2]{Lima}, \cite[Lemma~3.3]{Alves25}.  

Take any $\bs{u}\in \mc{M}$ and consider the cross-entropy 
\[
h_{\bs{u}}(\bs{x}):= - \sum_e u_e \log x_e.
\]
It turns out that this function decreases along trajectories of the averaged flow~\eqref{Fedef}: for $\frac{d}{dt} \x = \bs{F}(\x)$, one has 
\begin{equation}\label{eq:h-decrease}
\frac{d}{dt} h_{\bs{u}}(\bs{x}) \le 0.
\end{equation}
Indeed, from \eqref{ddtlogx} and $\sum_e u_e=1$ we have 
\begin{align}
\frac{d}{dt} h_{\bs{u}}(\bs{x})&=- \sum_e u_e \cdot \frac{d}{dt} (\log x_e) =- \sum_e u_e (r_e(\x) -1) \nonumber
\\ 
&= -\left(-1 + \sum_e u_e \sum_{A\ni e} \frac{p_A}{S_A(\x)}\right)  = -\left(-1 + \sum_A p_A \sum_{e\in A} \frac{u_e}{S_A(\x)} \right)
\nonumber\\ 
&= -\sum_A p_A \left( \frac{S_A(\bs{u})}{S_A(\bs{x})} -1 \right).\label{eq:d/dt}
\end{align}
For any $y>0$ one has $\log y\le y-1$.   Applying this to \eqref{eq:d/dt} with $y=\frac{S_A(\bs{u})}{S_A(\bs{x})}$ yields
\[
\frac{d}{dt} h_{\bs{u}}(\bs{x}) \le -\sum_A p_A \log \frac{S_A(\bs{u})}{S_A(\bs{x})} = L(\bs{x})- L(\bs{u}) \le 0
\]
in the interior of $\Delta$, with the equality if and only if $\bs{x}\in \mc{M}$. 
Again, it turns out that there is a stochastic version of the inequality~\eqref{eq:h-decrease}.  Let $\bt_n$ be the (non-random) total sum of counts of all colours at time $n$: 
\[
\bt_n:=\sum_{e\in E}N_{e}(n)=n+|E|,
\]  
and consider the probability-normalised weights 
\[
\widehat{X}_e(n):= \frac{N_e(n)}{\overline{N}_n} = \frac{n}{\overline{N}_n} X_e(n);
\]
the factor $\frac{n}{\overline{N}_n}$ tends to~$1$ as $n\to \infty$, but it is preferable here to work with these exactly probability-normalised weights. 
One then has 
\begin{equation}
\log \widehat{X}_e(n) = \log N_e(n) - \log \overline{N}_n\label{logXhat},
\end{equation} motivating the following stochastic analogue of the cross-entropy function $h_{\bs{u}}(\bs{x})$.
For any $\bs{u}\in \mc{M}$, define
\begin{equation}\label{eq:super-def}
Z^{\bs{u}}_n:=H(\bt_n)-\sum_{e\in E}u_e H(N_{e}(n))=\sum_{e\in E}u_e\big(H(\bt_n)-H(N_{e}(n))\big).
\end{equation}
Then, the following proposition holds.
\begin{proposition}
\label{lem:supermart}
$(Z_n^{\bs{u}})_{n\ge 0}$ is a nonnegative supermartingale for the filtration~$\mc{F}_n$. In particular, the sequence  $Z_n^{\bs{u}}$ converges almost surely. 

Finally, almost surely one has
\begin{equation}\label{eq:L-conv}
\sum_{n=0}^\infty \frac{1}{\bt_n} \left( L_* - L(\widehat{\X}(n)) \right) < \infty,
\end{equation}
and hence, all the accumulation points of the sequence $\widehat{\bs{X}}(n)$ almost surely belong to~$\mc{M}$.
\end{proposition}
We provide the proof of this proposition below, in Section~\ref{s:proofs}. Note, that this proposition implies a part of conclusion~\ref{i:supp-limit} of Theorem~\ref{thm:main}:
\begin{corollary}\label{cor:survives}
For every colour $e\in I_*$, almost surely $\liminf_{n\to\infty} \widehat{X}_e(n)>0$.
\end{corollary}
\begin{proof}
Choose $\bs{u}\in\ri(\mc{M})$, so that by Lemma~\ref{lem:s*} we have $\supp \bs{u}=I_*$.  Now, as for every colour $e\in I_*$ we have $u_e>0$, the inequality 
\[H(n)-H(m)=\sum_{j=m}^{n-1}\frac{1}{j}\ge \int_m^n\frac{1}{x}dx=\log(n/m)\]
gives 
\[
Z_n^{\bs{u}}\ge -u_e\log \widehat X_e(n),
\quad \text{
and therefore } \quad 
\widehat X_e(n)\ge\exp(-Z_n^{\bs{u}}/u_e).
\]
Convergence of $Z_n^{\bs{u}}$ therefore keeps that coordinate away from
zero, concluding the proof.
\end{proof}

\subsection{Proofs}\label{s:proofs} 
\begin{proof}[Proof of Proposition~\ref{prop:finite_cycle}]
Note first that an increment of the tally $N_e$ at time $n+1$ means that
\[
H(N_e(n+1))-H(N_e(n))=H(N_e(n)+1)-H(N_e(n))= \frac{1}{N_e(n)}.
\]
Thus,
\begin{equation}\eta^{\bs{c}}_{n+1}-\eta^{\bs{c}}_{n}=\frac{c_{\mathfrak{C}_{n+1}}}{N_{\mathfrak{C}_{n+1}}(n)},\label{etadiff}
\end{equation}
where we recall that $\mathfrak{C}_n$ is the $n$-th colour chosen.  Since
\begin{equation}
\P(\mathfrak{C}_{n+1}=e|\mc{F}_n)=\sum_{A \ni e}p_A \frac{N_e(n)}{\sum_{e'\in A}N_{e'}(n)}, 
\end{equation}
we obtain
\begin{equation}
\E[\eta^{\bs{c}}_{n+1}-\eta^{\bs{c}}_{n}\mid\mc{F}_n] = \sum_A \sum_{e\in A}  c_e\cdot \frac{1}{N_e(n)} \cdot p_A \cdot \frac{N_e(n)}{\sum_{e'\in A} N_{e'}(n)}.\label{trousers1}
\end{equation}

Cancelling $N_e(n)$ out in~\eqref{trousers1} 
we thus get 
\[
\E[\eta^{\bs{c}}_{n+1}-\eta^{\bs{c}}_{n}\mid\mc{F}_n] = \sum_A \frac{p_A}{\sum_{e'\in A} N_{e'}(n)} \cdot \underbrace{\sum_{e\in A} c_e}_{=0} = 0.
\]
So $\eta^{\bs{c}}_{n}$ is indeed a martingale. 
 
From \eqref{etadiff} and the fact that $N_e(k)-1$ is the number of times that colour~$e$ has been selected in the first $k$ selections, we also get
\begin{align}\label{eq:finite_optional_squares}
 \sum_{n=0}^{k-1}(\eta^{\bs{c}}_{n+1}-\eta^{\bs{c}}_{n})^2
 &    =\sum_e c_e^2 \sum_{n=0}^{k-1}\frac{\indic{\mathfrak{C}_{n+1}=e}}{N_e(n)^2}    \\
&=
 \sum_e c_e^2\sum_{j=1}^{N_e(k)-1}\frac1{j^2}
 \le\left(\sum_{j=1}^{\infty}\frac1{j^2}\right)\sum_e c_e^2.
\end{align}
Now, $\eta^{\bs{c}}_0=0$, and the increments of a martingale at different moments are always uncorrelated, hence the variance of their sum is the sum of their variances. So taking the expectation 
in \eqref{eq:finite_optional_squares} 
yields 
\[
\Var(\eta^{\bs{c}}_{k}) \le \left(\sum_{j=1}^{\infty}\frac1{j^2}\right)\sum_e c_e^2 < \infty,
\]
thus proving the uniform bound for the variance and hence the convergence of the martingale $\eta^{\bs{c}}_k$.

Now, in order to establish~\eqref{eq:c-X-limit}, note first that for an accumulation point~$\x$,  $x_e>0$ implies that the tally $N_e(n)$ grows to infinity as $n\to\infty$. The asymptotics~\eqref{eq:H-log} for $H(m)$ then imply that for $e$ with $x_e>0$, 
\begin{equation}\label{eq:H-N-e}
H(N_e(n)) = \log N_e(n) + \gamma + o(1), \quad n\to \infty.
\end{equation}
Multiplying \eqref{eq:H-N-e} by the corresponding $c_e$, and summing over  $e$ such that $c_e\ne 0$, we get
\begin{equation}\label{eq:H-eta}
\eta^{\bs{c}}_n = \sum_{e\in I_*} c_e H(N_e(n)) = 
\sum_{e:\, c_e\ne 0} c_e \log N_e(n) + \sum_{e:\, c_e\ne 0} c_e  \gamma + o(1), \quad n\to \infty.
\end{equation}
Since $\sum_e c_e =0$ and 
$\log N_e(n) = \log n + \log X_e(n)$, we can rewrite~\eqref{eq:H-eta} as 
\begin{equation}\label{eq:H-eta-X}
\eta^{\bs{c}}_n = \sum_{e:\, c_e\ne 0} c_e \log X_e(n) + o(1), \quad n\to\infty.
\end{equation}
Passing to the limit over a subsequence~$(n_k)$, over which $\X(n)$ converges to the point $\x$, and thus $\log X_e(n)$ to $\log x_e$ for each $e$ such that $c_e\ne 0$, finally transforms~\eqref{eq:H-eta-X} into 
\[
\eta^{\bs{c}}_{\infty} = \lim_k  \eta^{\bs{c}}_{n_k} = \lim_k \sum_{e:\, c_e\ne 0} c_e \log X_e(n_k) = 
\sum_{e:\, c_e\ne 0} c_e \log x_e,
\]
thus concluding the proof.
\end{proof}

\begin{proof}[Proof of Proposition~\ref{lem:supermart}]
The right hand side of~\eqref{eq:super-def} immediately implies non-negativity of $Z_n^{\bs{u}}$ (as $\overline{N}_n\ge N_e(n)$ for all $e\in E$).

An explicit computation (similar to the start of the proof of Proposition \ref{prop:finite_cycle}) 
shows that 
\begin{align}
 \E[Z_{n+1}^{\bs{u}}-Z_n^{\bs{u}}\mid\mc{F}_n]&=
H(\bt_{n+1})-H(\bt_n)
\\
& +\sum_{e\in E}u_e \E\Big[H(N_e(n))-H(N_e(n+1)) \mid \mc{F}_n \Big]\nonumber\\ 
&=\frac{1}{\bt_n}-\sum_{e \in E}u_e\frac{1}{N_e(n)}\sum_{A \ni e}p_A\frac{N_e(n)}{\sum_{e'\in A}N_{e'}(n)} \nonumber\\
&= -\frac1{\bt_n}
   \left(\sum_Ap_A \left[\frac{S_A(\bs{u})}
  {S_A(\widehat{\X}(n))}-1\right] \right).
\label{eq:finite_super_drift}
      \end{align}
For $\x\in\Delta_{\mathrm{reg}}$, the inequality $\log y\le y-1$, applied for each 
$y=\frac{S_A(\bs{u})}{S_A(\widehat{\X}(n))}$, yields
\begin{align*}
 \E[Z_{n+1}^{\bs{u}}-Z_n^{\bs{u}}\mid\mc{F}_n] &\le - \frac{1}{\overline{N}_n} \sum_A p_A 
 \log \frac{S_A(\bs{u})} {S_A(\widehat{\X}(n))} 
 \\ 
 &= - \frac{1}{\bt_n} \left( L_* - L(\widehat{\X}(n)) \right) \le 0.
\end{align*}
Thus $(Z^{\bs{u}}_n)$ is a nonnegative supermartingale, and the
supermartingale convergence theorem gives
\begin{equation}\label{eq:finite_Z_converges}
 Z_n^{\bs{u}}\longrightarrow Z_\infty^{\bs{u}}<\infty
 \quad\hbox{almost surely}.
\end{equation}

For the last part of the proposition, taking expectations in \eqref{eq:finite_super_drift}, summing, and using
nonnegativity of~$Z_k^{\bs{u}}$ gives
\[
 \E\Bigg[\sum_{n=0}^{\infty}
      \frac{L_*-L(\widehat{\X}(n))}{\bt_n}\Bigg]\le Z_0^{\bs{u}}<\infty,
\]
thus the sum in the left hand side is finite almost surely.

 Now, all the accumulation points of $\widehat{\X}(n)$ belong to $\mc{M}$ if and only if for every $\delta>0$ almost surely there exists $n_0$ such that for all $n>n_0$ one has $\dist_1(\widehat{\X}(n),\mc{M})<\delta$, where $\dist_1$ is the $\ell^1$-distance in~$\R^E$. Assume that is not the case: then, for some $\delta>0$, the distance between $\widehat{\X}(n)$ and $\mc{M}$ exceeds $\delta$ infinitely often with positive probability.

Next, note that the sequence $\widehat{\X}(n)$ changes sufficiently slowly: as the vector of tallies changes by~$1$ in the $\ell^1$-norm, one has 
\[
 \|\widehat{\X}(n+1)-\widehat{\X}(n)\|_1\le\frac2{\bt_n+1}.
\]
In particular, if $\dist_1(\widehat{\X}(n),\mc{M})>\delta$, then for $n\le n' \le (1+\frac{\delta}{4}) n$ one has
\[
\dist_1(\widehat{\X}(n'),\mc{M})\ge  \dist_1(\widehat{\X}(n),\mc{M}) - (n'-n) \cdot \frac{2}{n+1} >\frac{\delta}{2}. 
\]
Let 
\[
\eps:=\min\{L_*-L(\x) \mid \x\in \Delta, \quad \dist_1(\x,\mc{M})\ge \frac{\delta}{2}\} > 0.
\]
Then summing over integers $n'\in [n, (1+\frac{\delta}{4})n]$ one has for $n\ge |E|$
\[
\sum_{n'=n}^{(1+\frac{\delta}{4}) n}  \frac{1}{\bt_n} \left( L_* - L(\widehat{\X}(n)) \right) \ge \frac{\frac{\delta}{4}n\eps}{(1+\frac{\delta}{4})n+|E|}  \ge  \frac{\delta\eps}{8+\delta}=:\eps' > 0.
\]
Hence, on an event that $\dist_1(\widehat{\X}(n),\mc{M})>\delta$ infinitely often, the series~\eqref{eq:L-conv} has a tail sum exceeding $\eps'$ after any moment $n_0$, and thus diverges. As this series converges almost surely, we get a contradiction; thus, all the accumulation points of $\widehat{\X}(n)$ belong to $\mc{M}$.
\end{proof}

\begin{proof}[Proof of Theorem~\ref{thm:main}]
Due to Proposition~\ref{lem:supermart}, almost surely all the accumulation points of the sequence $(\widehat{\X}(n))$ belong to $\mc{M}$; in particular, for any $e\notin I_*$, almost surely $\widehat{X}_e(n)\to 0$ as $n\to\infty$. 

Also, let $\ell:=\{\x \mid \sum_e x_e=1\}$ be the affine hyperplane of the probability normalization. Then, as $\mc{M}\subset \Delta \subset \ell$, one also has 
\[
R_* = \textrm{aff}(\mc{M}) \subset \ell.
\]
In particular, as $\Delta=\ell \cap \{\x \mid \forall e\in E \quad x_e \ge 0\}$, one has 
\begin{equation}\label{eq:M-x-positive}
\Delta\cap R_* = \{\x \mid \forall e\in E \quad x_e \ge 0\} \cap R_*
\end{equation}
and hence
\[
\mc{M}=\Delta \cap R_* = R_* \cap \bigcap_{e\in E} \{\y \mid y_e\ge 0\}= R_* \cap \bigcap_{e\in I_*} \{\y \mid y_e\ge 0\};
\]
the last equality comes from the observation that as for $e\notin I_*$ one has $x_e=0$ for every $\x\in \mc{M}$, the same applies to their affine combinations.
Thus, $\mc{M}$ is obtained from the space $R_*$ by intersection with the half-spaces $\{y_e\ge 0\}$, and hence, the highest dimension faces of $\mc{M}$ are of the form
\[
\partial_e \mc{M}:=\{\y\in \mc{M} \mid y_e=0\}, \quad e\in I_*.
\] 
This shows that 
\[
\ri(\mc{M}) = \mc{M}\setminus \bigcup_{e\in I_*} \{\x\in \mc{M} \mid x_e=0\}.
\]
Hence, Corollary~\ref{cor:survives} implies that all the accumulation points of $(\widehat{\X}(n))$ almost surely belong to $\ri(\mc{M})$. In order to establish the almost sure convergence of this sequence, it  suffices to show that almost surely there is only one accumulation point of this sequence.

Recall now that $\Vs$ is the vector space formed by strong dependence vectors.  Choose a basis $\bs{c}_1,\dots,\bs{c}_d$ for $\Vs$.  By Proposition~\ref{prop:finite_cycle}, almost surely all of the martingales $\eta^{\bs{c}_j}_n$ converge.  Now, any $\bs{c}\in \Vs$ can be written as $\bs{c}=\sum_{j=1}^d s_j \bs{c}_j$,  and hence $\eta^{\bs{c}}_n=\sum_{j=1}^d s_j \eta^{\bs{c}_j}_n$.  Thus almost surely all the martingales $\eta^{\bs{c}}_n$ (for all $\bs{c}\in \Vs$) converge.

On the other hand, if $\bs{a}$ is an accumulation point of the sequence $(\widehat{\X}(n))$, conclusion~\eqref{eq:c-X-limit} of Proposition~\ref{prop:finite_cycle} states that for every $\bs{c}\in\Vs$ one has
\begin{equation}\label{eq:eta-a}
\eta_{\infty}^{\bs{c}} = \sum_{e \in I_*} c_e \log a_e.
\end{equation}
These limits allow us to identify a unique point in $\mc{M}$; indeed, assume that the sequence $(\widehat{\X}(n))$ has two different accumulation points, $\bs{a}^{(1)}$ and $\bs{a}^{(2)}$.  Then, due to Lemma~\ref{r:Vs} their difference $\bs{c}:=\bs{a}^{(1)}-\bs{a}^{(2)}$ is a strong dependence vector.   Take the difference of the right hand sides of~\eqref{eq:eta-a} for $\bs{a}^{(1)}$ and $\bs{a}^{(2)}$: one gets
\begin{equation}\label{eq:a-c-incr}
\sum_{e\in I_*} c_e (\log a^{(1)}_e - \log a^{(2)}_e) = \sum_{e\in I_*} (a^{(1)}_e - a^{(2)}_e) (\log a^{(1)}_e - \log a^{(2)}_e) >0,
\end{equation}
as each summand is nonnegative, and at least one is strictly positive. On the other hand, this difference is equal to the difference of left hand sides $\eta^{\bs{c}}_{\infty}-\eta^{\bs{c}}_{\infty}$, and thus should vanish. This contradiction proves the uniqueness of the accumulation point.
\end{proof}
\begin{remark}\label{r:injective}
In fact, the argument at the end of the proof implies that the map 
\begin{equation}\label{eq:Phi-def}
\Phi:\ri(\mc{M}) \to\R^d, \quad \bs{a} \mapsto \left(\sum_{e \in I_*} c_{j;e} \log a_e\right)_{j=1,\dots,d},
\end{equation}
where $(\bs{c}_1,\dots,\bs{c}_d)$ is the basis of $\Vs$, is injective.
\end{remark}

\section{Rubin's construction and the limit laws}
\label{sec:finite_rubin}

\subsection{Rubin's construction}
In order to prove Theorem~\ref{thm:ac}, we will  provide a Rubin  construction of the reinforcement process.  The construction works for a given \emph{fixed} sequence $(\mf{A}_n)$ of urn selections, not just for an i.i.d.~sequence.  For such a given sequence we  construct the corresponding counting processes $N_e(n)$ and colour selections $\mf{C}_n$, as follows:  starting with $N_e(0)=1$ for each $e$, and given $\mc{F}_{n-1}$ (defined as before) at time $n$ we choose $\mf{C}_n$ from $\mf{A}_n$ (which is now deterministic) with $e'\in \mf{A}_n$ being chosen with probability proportional to $N_{e'}(n-1)$, and we set $N_e(n)=N_e(n-1)+\indic{\mf{C}_n=e}$.  We call the process $(N_e(n), \mf{C}_n)_{e\in E, n\in \N}$ the $(\mf{A}_n)_{n \in \N}$-WARM.  Note that since the counts start at 1, the number of times that $e$ has been selected/reinforced by time $n$ is equal to $N_e(n)-1$. 

Take independent random variables $(\xi^{(e)}_j)_{e\in E,j\ge1}$ with the
$\mathrm{Exp}(1)$ distribution. Now, we consider copies~$\R_e$ of the real line, 
indexed by the colours $e\in E$, and place on the line $\R_e$ balls of the colour~$e$ at points that are given by the partial sums
\[
 \tau^{(e)}_{k}=\sum_{j=1}^{k} \frac{1}{j}\, \xi^{(e)}_j
\]
of the divergent series $\sum_j \frac{1}{j} \xi^{(e)}_j$. On each line we place a moving ``cursor'', recurrently defining sequences $(T^{(e)}_{n})_{e\in E, \, n\ge 0}$; all the cursors start at $T^{(e)}_{0}=0$. Now, for a given sequence $(\mf{A}_n)$ of urns, at each next step $n$, we proceed as follows. We advance the cursors for colours $e\in \mf{A}_n$ until one of them reaches the next ball; formally speaking, we set $N_e(0)=1$ for every $e$ and let
\begin{equation}
\label{eq:R-1}
 R_n=\min_{e\in\mf{A}_n}
               \{\tau^{(e)}_{N_e(n-1)}-T^{(e)}_{n-1}\} \quad \text{and} \quad T^{(e)}_{n}=T^{(e)}_{n-1}+R_n\indic{e\in\mf{A}_n}.
\end{equation}
Now, let $\mf{C}_n\in \mf{A}_n$ be the a.s.~unique minimising element in the minimum taken in~\eqref{eq:R-1}, and set
 \begin{equation}
\label{eq:T-2} 
N_e(n)=N_e(n-1)+\indic{e=\mf{C}_n}.
\end{equation}
\begin{proposition}
For any sequence $(\mf{A}_n)$ of urns, the process $(N_e(n), \mf{C}_n)_{e\in E, n\in \N}$ coincides with (i.e.~has the same law as) the $(\mf{A}_n)_{n \in \N}$-WARM.
\end{proposition}
\begin{proof}
Since $N_e(0)=1$, after $n$ steps, $N_e(n)$ has been incremented $N_e(n)-1$ times.  The $e$ cursor is at position $T_n^{(e)}$, where $\tau^{(e)}_{N_e(n)-1}\le T_n^{(e)}< \tau^{(e)}_{N_e(n)}$.

It follows from the same argument as the classical Rubin's construction: conditionally on 
$(T^{(e)}_{j})_{e\in E, \, j\le n}$ and $(\mf{C}_j)_{j\le n}$, 
the differences $\tau^{(e)}_{N_e(n)}-T^{(e)}_{n}$ have the distribution of $\frac{1}{N_{e}(n)} \, \text{Exp(1)}$ 
(in particular this uses the memoryless property of exponential random variables). Thus, the probability of a colour $e\in \mf{A}_{n+1}$ being chosen as the minimiser is proportional to $N_{e}(n)$.
\end{proof} 

\subsection{Limit law for the dependence martingales and proofs of Theorems~\ref{thm:ac} and~\ref{thm:subgraphs}}
 
We are now going to use (a coupling with) Rubin's construction in order to prove Theorem~\ref{thm:ac}. To do so, let us first define an auxiliary martingale for each color. Namely, let 
\[
\eta^{(e)}_k := \tau^{(e)}_{k} - \E[\tau^{(e)}_{k}] = \sum_{j=1}^k  \frac{\xi^{(e)}_j-1}{j}, \quad \eta^{(e)}_{\infty}:=\lim_{k\to\infty} \eta^{(e)}_k.
\]
Then, we have the following.
\begin{proposition}\label{p:Rubin}
Almost surely, the limits $\eta^{(e)}_{\infty}$ exist for all $e\in E$, and are i.i.d.  Moreover, assume that the sequence of urns $(\mf{A}_n)$ is such that for each urn $A\in \mathcal{A}$, one has 
\begin{equation}\label{eq:A-limsup}
\limsup_{n\to\infty} \frac{\#\{j\le n : \mf{A}_j=A\}}{n} >0.
\end{equation}
Then almost surely for every dependence vector $\bs{c}\in \Vs$, one has 
\begin{equation}\label{eq:eta-c-from-e}
\eta^{\bs{c}}_{\infty}=-\sum_{e\in E} c_e \eta^{(e)}_{\infty}.
\end{equation}
\end{proposition}

Before proving this proposition, let us discuss its implications. 
For each colour~$e\in E$, random variable $\eta^{(e)}_{\infty}$ is a sum of independent random variables. It is not difficult to see that for each $k>1$, the partial sum $\eta^{(e)}_{k}$ has a uniformly continuous density, that is positive on $(-H(k+1),+\infty)$, and by passing to the limit, that
\[
\eta^{(e)}_{\infty} = \eta^{(e)}_{k} + \sum_{j=k+1}^{\infty}  \frac{\xi^{(e)}_j-1}{j}
\] 
has a uniformly continuous and everywhere positive density.  
 
Hence, the distribution of $(\eta^{(e)}_{\infty})_{e\in E}$ is absolutely continuous with positive continuous density in $\R^{E}$. In fact, as one can see from the proof, this already would suffice to prove Theorem~\ref{thm:ac}.
However, the limit is actually known explicitly. Due to~\cite[Theorem~3]{Hall78} (see also~\cite[Section~2.2]{NBZ}), the sum~$\tau_n$ has the same distribution as the maximum of $n$ independent  exponential Exp$(1)$ random variables. After obtaining  the distribution function of such a maximum, a straightforward computation provides the following explicit answer.

\begin{proposition}[Law of $\eta^{(e)}_{\infty}$, {\cite{Hall78}}]
\label{prop:Hall}
The distribution of $\eta^{(e)}_{\infty}$ is absolutely continuous, having distribution function and density given by
\begin{equation}\label{eq:finite_eta_density}
F(s)=\exp(-\exp(-s-\gamma)), \quad f(s)=\exp\{-s-\gamma-\exp(-s-\gamma)\},\quad s\in\R
\end{equation}
respectively, where $\gamma$ is the Euler constant. Equivalently, $W_e=\exp(-\eta^{(e)}_\infty-\gamma)$ is distributed as  Exp$(1)$.
\end{proposition}

In preparation for proving Proposition \ref{p:Rubin} we will need the following lemma (that is actually the place where the condition~\eqref{eq:A-limsup} is used).

\begin{lemma}\label{l:reinforced}
Under condition~\eqref{eq:A-limsup}, almost surely every color $e\in E$
is reinforced infinitely often: $N_e(n)\to\infty$ as $n\to \infty$.
\end{lemma}
\begin{proof}
Fix $A\in \mc{A}$ and let 
\[\kappa_n=\frac{\#\{j\in (\frac{n}{2}, n] : \mf{A}_j=A\}}{n}.\]
Then condition~\eqref{eq:A-limsup} implies also 
\begin{equation}\label{eq:limsup-2}
\limsup_{n\to\infty}\kappa_n>0.
\end{equation}
Indeed, one has 
\[
\#\{j\le n :\mf{A}_j=A\} = \#\{j\le \frac{n}{2} : \mf{A}_j=A\} + n\kappa_n
\]
and dividing by $n$, one gets
\[
\frac{\#\{j\le n : \mf{A}_j=A\}}{n} = \frac{1}{2} \frac{\#\{j\le \frac{n}{2} : \mf{A}_j=A\}}{n/2} +\kappa_n. 
\]
Hence, if the limit in~\eqref{eq:limsup-2} was equal to zero, one would have 
\[
\limsup_{n\to\infty} \frac{\#\{j\le n : \mf{A}_j=A\}}{n} \le \frac{1}{2}  \limsup_{n\to\infty}\frac{\#\{j\le \frac{n}{2} : \mf{A}_j=A\}}{n/2} + 0,
\]
thus implying that the upper limit vanishes (which  would contradict the assumption~\eqref{eq:A-limsup}).

Now, if $\kappa_n \ge \eps$, then among reinforcements on steps $j\in (\frac{n}{2}, n]$ at least $\eps n$ are in the urn $A$. At step $j$, one has 
\[\sum_{e'\in A} N_{e'}(j) \le \overline{N}_j =j + \overline{N}_0, 
\]
hence if $\mf{A}_j=A$, then the probability of not reinforcing the color $e$ is at most $1-\frac{1}{j+\overline{N}_0}$.
Thus, the probability that the colour $e$ never gets reinforced between moments $\frac{n}{2}$ and $n$ is at most $\left(1-\frac{1}{n+\overline{N}_0}\right)^{n\eps}<1-\delta$, for some $\delta>0$, and all $n$.

Choose $\eps>0$ sufficiently small so that $\limsup \kappa_n>\eps$.  
Then there are infinitely many $n$ such that $\kappa_n>\eps$.  In particular there is a subsequence $(n_m)_{m \in \N}$ with $\kappa_{n_m}>\eps$ and $n_m\ge 2n_{m-1}$.  The intervals $(n_m/2,n_m]$ for $m \in \N$ are disjoint, and the probability that 
after some $m$, $e$ is not chosen in any of them is equal to zero, thus concluding the proof.
\end{proof}

\begin{proof}[Proof of Proposition~\ref{p:Rubin}]
As a sum of independent mean 0 random variables $(\eta^{(e)}_k)$  is a martingale.  It has uniformly bounded variance since 
\begin{align*}
\Var(\eta^{(e)}_k) &= 
\sum_{j=1}^k\E\Big[\Big(\frac{\xi^{(e)}_j-1}{j}\Big)^2\Big]=\sum_{j=1}^k \frac{1}{j^2} < \sum_{j=1}^{\infty} \frac{1}{j^2}<\infty;
\end{align*}
hence, for every $e$, $\eta^{(e)}_k$ converges almost surely and in~$L^2$ as $k \to \infty$.

We claim that for every dependence vector $\bs{c}\in \Vs$, for every $n\ge 0$ one has 
\begin{equation}\label{eq:c-T-n}
\sum_{e\in E} c_e T^{(e)}_{n} =0.
\end{equation}
To establish~\eqref{eq:c-T-n} by induction on $n$ it suffices to note that it trivially holds for $n=0$, and that for the increment between $n-1$ and $n$ one has 
\[
\sum_{e\in E} c_e T^{(e)}_{n}- \sum_{e\in E} c_e T^{(e)}_{n-1} = \sum_{e\in E} c_e (T^{(e)}_{n}-T^{(e)}_{n-1}) = R_n\sum_{e\in \mf{A}_n} c_e  =0,
\]
where we have used \eqref{eq:R-1}, 
and the definition of the dependence vector.

By Lemma~\ref{l:reinforced}, $N_e(n)\to\infty$ almost surely for every colour $e$.  
The differences $\tau^{(e)}_k-\tau^{(e)}_{k-1}= \frac{1}{k} \xi^{(e)}_k$ almost surely tend to zero. 
Now $T^{(e)}_n$ is the position of the cursor on line $e$ when $n$ colour selections have been made.  Therefore almost surely
\[
\tau^{(e)}_{N_e(n)-1} \le T^{(e)}_n \le \tau^{(e)}_{N_e(n)},
\]
hence  
\[
 0\le T^{(e)}_{n}-\tau^{(e)}_{N_e(n)-1}
           \le\frac{\xi^{(e)}_{N_e(n)}}{N_e(n)}.
\]
Since $N_e(n)\to \infty$, we obtain
\begin{equation}\label{eq:T-tau-diff}
\lim_{n\to\infty} (T^{(e)}_{n}-\tau^{(e)}_{N_e(n)-1})= 0.
\end{equation}

Taking a linear combination of the  limits~\eqref{eq:T-tau-diff} 
with coefficients $c_e$, gives 
\begin{equation}\label{eq:sumT-tau-diff}
\lim_{n\to\infty}\Big( \sum_{e\in E} c_e T^{(e)}_{n} - \sum_e c_e \tau^{(e)}_{N_e(n)-1}\Big)= 0,
\end{equation}
and as the first sum is identically zero due to~\eqref{eq:c-T-n}, one gets
\[
\lim_{n\to\infty} \sum_e c_e \tau^{(e)}_{N_e(n)-1}= 0.
\]
Recalling \eqref{Hdef} we have 
\begin{equation}
\label{eq:eta-H-N}
 \tau^{(e)}_{k-1}=
 \sum_{j=1}^{k-1} \frac{1}{j}\, (\xi^{(e)}_j -1) + 
 \sum_{j=1}^{k-1} \frac{1}{j}  = \eta^{(e)}_{k-1} + H(k).
\end{equation}
Substituting $k=N_e(n)$ into~\eqref{eq:eta-H-N}, multiplying by $c_e$, summing over $e\in E$, and passing to the limit, one gets 
\begin{align*}
0= \lim_{n\to\infty} \sum_{e\in E} c_e \tau^{(e)}_{N_e(n)-1}&=\lim_{n\to\infty} \sum_{e\in E} c_e \left(\eta^{(e)}_{N_e(n)-1} + H(N_e(n)) \right) 
\\
&=\sum_{e\in E} c_e \eta^{(e)}_{\infty} + \lim_{n\to\infty} \sum_e c_e H(N_e(n))  =0.
\end{align*}
The last limit is, by definition, $\eta^{\bs{c}}_{\infty}$ (see Eq.~\eqref{eq:eta-def} and Proposition \ref{prop:finite_cycle}), hence 
\[
\sum_{e\in E} c_e \eta^{(e)}_{\infty}+\eta^{\bs{c}}_{\infty} =0.
\]
\end{proof}

\begin{proof}[Proof of Theorem~\ref{thm:ac}]
Consider the map $\Phi:\ri(\mc{M}) \to \R^d$, defined by~\eqref{eq:Phi-def}. From conclusion~\eqref{eq:c-X-limit} of Proposition~\ref{prop:finite_cycle} the limit $\X$ almost surely satisfies 
\begin{equation}\label{eq:appl-Phi}
\Phi(\X) = (\eta^{\bs{c}_1}_{\infty},\dots,\eta^{\bs{c}_d}_{\infty}).
\end{equation}
On the other hand, define 
\[
\Psi:\R^E \to \R^d, \quad \Psi(\y) = \left(-\sum_{e\in E} c_{j;e} y_e\right)_{j=1,\dots,d}.
\]
Then from conclusion~\eqref{eq:eta-c-from-e} of Proposition~\ref{p:Rubin}, one almost surely has 
\begin{equation}\label{eq:appl-Psi}
\Psi((\eta^e_{\infty})_{e\in E}) =  (\eta^{\bs{c}_1}_{\infty},\dots,\eta^{\bs{c}_d}_{\infty}).
\end{equation}
Joining~\eqref{eq:appl-Phi} with~\eqref{eq:appl-Psi}, we get 
\[
\Phi(\X) = \Psi((\eta^{(e)}_{\infty})_{e\in E});
\]
in particular, the distributions of the left and the right hand sides coincide. The distribution in~\eqref{eq:appl-Psi} in a push-forward under a linear map~$\Psi$ of an absolutely continuous distribution on $\R^E$ with a positive continuous (and exponentially decreasing at infinity) density 
\[
\rho(\bs{s}) = \prod_{e\in E} \exp\{-s_e-\gamma-\exp(-s_e-\gamma)\}
\]
(the coordinates $\eta^{(e)}_{\infty}$ are independent with densities given by~\eqref{eq:finite_eta_density}).  Hence, its image under a linear map $\Psi$ is also absolutely continuous with a positive continuous density; in particular, it is fully supported on~$\R^d$.

Due to Remark~\ref{r:injective}, we know that the map~$\Phi$ is injective. Moreover, similar arguments actually imply that the differential $D\Phi|_{\x}$ is non-degenerate at any point $\x\in\ri(\mc{M})$. Indeed, for every $\x\in\ri(\mc{M})$ and any nonzero tangent vector $\bs{c}=\sum_{j=1}^{d} y_j \bs{c}_j \in \Vs$, one has
\[
\langle D\Phi|_{\x}(\bs{c}), (y_1,\dots,y_d) \rangle 
=  \sum_{e\in I_*} \frac{c_{e}^2}{x_e} 
>0
\]
(this can be seen as an infinitesimal version of~\eqref{eq:a-c-incr}).
This implies $D\Phi|_{\x}(\bs{c})\neq (0,\dots,0)$, and thus, the map $\Phi$ is a diffeomorphism on its image. Moreover, again due to~\eqref{eq:a-c-incr} the map $\Phi$ is a proper map; as its image is dense in~$\R^d$ (the distribution of~\eqref{eq:appl-Psi} is fully supported), the map $\Phi:\ri(\mc{M})\to \R^d$ is a diffeomorphism. Finally, the distribution of 
\begin{equation}\label{eq:X-from-eta-e}
\X=\Phi^{-1}\circ \Psi ( (\eta^{(e)}_{\infty})_{e\in E} ) 
\end{equation}
is thus absolutely continuous on $\ri(\mc{M})$ (with respect to the Lebesgue measure on~$R_*$), and has a positive continuous density. This concludes the proof.
\end{proof}

\begin{proof}[Proof of Theorem~\ref{thm:subgraphs}]
For the process on the set of surviving colours $I_*$, the new set $\mc{M}'$ is the image of the initial set $\mc{M}$ under the restriction on~$I_*$. The new space of strong dependence vectors is also obtained from $\Vs$ by restriction to the set of colours $I_*$ (the coordinates, associated to the colours from the complement $E\setminus I_*$, vanish), the restrictions $\bs{c}'_1,\dots, \bs{c}'_d$ of the basis $\bs{c}_1,\dots, \bs{c}_d$ form the basis of this new space. The new maps $\Phi'$ also coincide with the previous one under the identification between $\mc{M}$ and $\mc{M}'$; finally, the kernel of the map $\Psi$ contains the subspace generated by the coordinates associated to vanishing colours $E\setminus I_*$, and taking a quotient by this subspace identifies it with the new map~$\Psi'$. Hence, the law of the limit $\X'$ for the restricted process coincides with the restriction of the law of the initial limit~$\X$. 

Moreover, an application of Rubin's construction shows that these two limits can be coupled in a way that $X$ is almost surely equal to $X'$, completed with zeros for all vanishing colours. Indeed, using for the restricted process the same random variables 
\[
(\xi')^{(e)}_j=\xi^e_j, \quad e\in I_*, \quad j\ge 1,
\]
we get the same values of the colour-associated martingales 
\[
(\eta')^{(e)}_{\infty}=\eta^{(e)}_{\infty}, \quad e\in I_*,
\]
and thus the same values for the dependence martingales $(\eta')^{\bs{c}}_{\infty}=\eta^{\bs{c}}_{\infty}$ (as $c_e=0$ for all $e\notin I_*$).
\end{proof}

\subsection{Distribution of the limit: proofs of Corollary~\ref{cor:F} and Theorem~\ref{thm:main2}}
\begin{proof}[Proof of Corollary~\ref{cor:F}]
Note that a \emph{fully supported} equilibrium always belongs to $\mc{M}$: indeed, at a fully supported equilibrium the gradient of a (non-strictly) concave function $L$ vanishes, and hence $L$ takes at this point its maximum. On the other hand, any point of $\mc{M}$ is automatically an equilibrium. Hence, the set of fully supported equilibria coincides with $\ri(\mc{M})$, if $I_*=E$, and is empty otherwise. The conclusion (0) then follows immediately.

For conclusion~(1), recall that by Theorem~\ref{thm:main} the limit $\X$ almost surely belongs to $\ri(\mc{M})$. If $\mathbb{F}$ consists of a single point, this point is a unique point of $\mc{M}$, and hence the limit $\X$ is indeed deterministic, and has all positive coordinates $X_e>0$. On the other hand, due to Theorem~\ref{thm:ac} the law of the limit $\X$ is absolutely continuous with respect to the ($R_*$-induced) Lebesgue measure on $\ri(\mc{M})$ with positive density, hence if the limit is deterministic with all positive coordinates, then this is the unique point of $\mc{M}$, and thus of $\mathbb{F}$. 

Finally, the conclusion (2) again follows from Theorem~\ref{thm:ac}: the projection of a measure that is absolutely continuous with respect to the Lebesgue measure on an affine subspace~($R_*$) on one of the coordinates~($x_e$) is either absolutely continuous, or a Dirac one if this coordinate is constant on this subspace. 
\end{proof}
\begin{proof}[Proof of Theorem~\ref{thm:main2}]
In the same way as for Corollary~\ref{cor:F}(2), the coordinate $X_e$ is deterministic if and only if the coordinate $x_e$ is constant on $\mc{M}$ (or, what is the same, on its affine span $R_*$). Otherwise its distribution is absolutely continuous, and non-constancy of $x_e$ on $R_*$ is equivalent to existence of two points $\bs{a},\bs{b}\in R_*$ with different $x_e$-coordinates, or, equivalently, to the existence of a strong dependence vector $\bs{c}=\bs{a}-\bs{b}$ with nonzero $x_e$-coordinate. This proves the conclusion (1).

For the conclusion (2), note that Theorem~\ref{thm:subgraphs} implies that without loss of generality we can assume $I_*=E$ (otherwise restricting the process to~$I_*$). Then, there exists a fully supported equilibrium~${\x}^0$. Now, recall from~\eqref{eq:M-x-positive} that
\begin{equation}\label{eq:M-R*}
\mc{M} = R_* \cap \{ \bs{x} \mid \forall e \quad x_e\ge 0\}.  
\end{equation}
Now, $x^0_e>0$ for all $e$, and $R_* = \x^0 + C_*$, where $C_*$ is the space of strong dependence vectors,
\[
C_* = \ker \tMa.
\]
As one has $x_e^0>0$ for all $e$, there exists a neighbourhood $U$ of the point $\x^0$, in restriction to which all the inequalities $x_e>0$ are satisfied, and hence (due to~\eqref{eq:M-R*}) such that 
\[
\mc{M}\cap U = R_* \cap U.
\]
Hence, $\dim \mc{M}=\dim R_* = |E| - \mathrm{rank} \,\tMa$. For the general case, performing a restriction on the colours $I_*$ one then obtains 
\[
\dim \mc{M} = |I_*| - \mathrm{rank}\, \tMai.
\]
This concludes the proof of conclusion (2).
\end{proof}

\section{Proofs of statements for finite graphs} 
\label{sec:intervals_cycles}

 \subsection{Equilibria for graphs: proof of Theorem \ref{thm:graphs}}
\label{sec:thm_graphs_proof}

\begin{proof}[Proof of Theorem \ref{thm:graphs}]
First, any positive solution of either displayed linear
system automatically has total mass one.  In the bipartite case, sum
$S_v$ over either parity class; in the non-bipartite case, sum over all
vertices and use $\sum_vS_v(\x)=2\sum_ex_e$.  Thus such a solution lies in
$\Delta_{\mathrm{reg}}$.
By definition, for any $\x\in \F$ we have $x_e>0$ for every $e\in E$.  Write $v\sim e$ to mean that $e$ is incident to $v\in V$.   
	
Suppose that $\x$ is such that $x_e>0$ for each $e\in E$.  Then the equilibrium equations (zeros of the vector field~\eqref{Fedef}) 	
	become 
	\[1=r_e(\x)=\sum_{v\sim e}\frac{p_{E_v}}{S_v(\x)},\]
	 for each $e\in E$.  
	If $G$ is bipartite then every edge $e$ has exactly one endvertex of each parity.  It follows that for each $e\in E$, 
	\[\sum_{v\sim e}p_{\pi(v)}=1,\]
 and therefore if $\x$ satisfies $S_v(\x)=\frac{p_{E_v}}{p_{\pi(v)}}$ then 
\[ r_e(\x)=\sum_{v\sim e}\frac{p_{E_v}}{p_{E_v}/p_{\pi(v)}}=1,
\]
i.e.~$\x$ satisfies the equilibrium equations.
	
	On the other hand, consider any neighbouring edges $e=(v_1,v_2)$ and $e'=(v_2,v_3)$ in $G$.  The equilibrium equations for $x_e$ and $x_{e'}$ are 
	\begin{align}
	\frac{p_{E_{v_1}}}{S_{v_1}(\x)}+\frac{p_{E_{v_2}}}{S_{v_2}(\x)}=1=\frac{p_{E_{v_3}}}{S_{v_3}(\x)}+\frac{p_{E_{v_2}}}{S_{v_2}(\x)}.
	\end{align}
	It follows that $p_{E_{v_3}}/S_{v_3}=p_{E_{v_1}}/S_{v_1}$ and more generally that $p_{E_v}/S_v$ is a constant for all $v$ of the same parity.  
	Therefore if $v$ is of parity 1 then 
	\[p_{\pi(v)}=\sum_{u\text{ of parity 1}}p_{E_u}=\frac{p_{E_v}}{S_v}\sum_{u\text{ of parity 1}}S_u=\frac{p_{E_v}}{S_{v}}\sum_{e\in E}x_e=\frac{p_{E_v}}{S_{v}}.\]
	This proves (i).
	
	To prove (ii), note that the above argument shows that if there is a path of even length in $G$ between vertices $v_1$ and $v_3$ then any $\x \in \F$  must satisfy $p_{E_{v_1}}/S_{v_1}=p_{E_{v_3}}/S_{v_3}$.  
Since in a connected non-bipartite graph there is an even-length walk between any two vertices this proves that there is a constant $c$ such that $c=p_{E_v}/S_v$ for every $v$ for any $\x \in \F$.  Since 
	\[1=\sum_{v\in V} p_{E_v}=c\sum_{v\in V} S_v=2c,\]
we obtain $c=1/2$ and the required
vertex sums.  Conversely, if $S_v(\x)=2p_{E_v}$ for every $v$, then
$r_e(\x)=1/2+1/2=1$ at each edge, so the positive vector is a fully
supported equilibrium.
\end{proof}

\subsection{Intervals: proof of Theorem \ref{thm:intervals}}\label{s:proof-intervals}

We start with a general remark that for a finite graph, \emph{checking} a given description of the set $\mc{M}$ is straightforward. Indeed, it suffices to take one point $\x$ from the declared set, and check that it satisfies the assumptions of Lemma~\ref{lem:rr*}(i)(c), thus ensuring that $\x\in\mc{M}$. Then, one calculates $s^*_A=S_A(\x)$ out of this point, thus defining the affine space $R'_*$ via~\eqref{eq:R-prime}, and finding~$\mc{M}$ via~\eqref{eq:M-via-R-prime} becomes a problem of linear algebra. 

In this section $G_j$ is an interval/path graph containing $j$ edges and \mbox{$j+1$} vertices.  We assume that the vertices are labelled from left to right as $0,1,\dots,j$, and the edges from left to right as $1,\dots, j$.

\begin{proof}[Proof of Theorem~\ref{thm:intervals}]
Let us pass from the rates to the probabilities normalisation: one has $\sum_{v} \lambda_v = j+1$ and thus $p_v = \frac{1}{j+1}$ for all $v\in \mc{A}$. 

For the even length case $j=2m$, the claim follows from Theorem~\ref{thm:graphs}(i). Indeed, there are $m+1$ and $m$ vertices in two parity classes, leading to the corresponding fractions $\frac{p_v}{p_{[\pi(v)]}}$ that are $\frac{1}{m+1}$ and $\frac{1}{m}$. Passing to the probabilities normalisation  transforms the predicted limit into
\[
\x=\frac{1}{m(m+1)}(m,1,m-1,2,\ldots,m-1,1,m),
\]
and indeed, for vertices $v$ of different parities one has 
\[
S_{{2k-1}}(\x)= \frac{(m+1-k)+k}{m(m+1)} = \frac{1}{m}, 
\]
\[
S_{{2k}}(\x)= \frac{k+(m-k)}{m(m+1)} = \frac{1}{m+1}, 
\]
thus ensuring that $\x\in\mathbb{F}$. Now, it is easy to see that $\x$ is the unique solution with the prescribed $s_v^*$. Indeed, 
\[
S_0(\x)=x_1, \quad S_1(\x)=x_1+x_2, \quad S_2(\x)=x_2+x_3, \dots,
\]
so one can consecutively determine $x_1,x_2,\dots$. Hence, $\x$ is the unique element of $\mathbb{F}$. Corollary~\ref{cor:F} then implies the almost sure convergence to this equilibrium.

For the case of the odd length $j=2m-1$, again, after passing to the probabilities normalisation one gets 
\[
\x^{(0)}=\frac{1}{m}(1,0,1,0,\dots,0,1).
\]
For every vertex $v$ one has $S_v(\x^{(0)})=\frac{1}{m}$, and thus for every colour $e$ one has 
\[
r_e(\x^{(0)}) = \frac{1/2m}{1/m} + \frac{1/2m}{1/m}=1,
\]
thus by Lemma~\ref{lem:rr*}(i) we have $\x^{(0)}\in \mc{M}$. Now, the system of equations 
\begin{equation}\label{eq:odd-interval-sums}
S_v(\x) = s_v^* = \frac{1}{m}
\end{equation}
on $\Delta$ has a unique solution (again, one consecutively determines $x_1,x_2,\dots$), hence $\mc{M}=\{\x^{(0)}\}$, and due to Theorem~\ref{thm:main} almost surely $\bs{X}=\x^{(0)}$.
\end{proof}

\subsection{Cycles: proof of Theorem \ref{thm:cycle}.}
\begin{proof}[Proof of Theorem \ref{thm:cycle}]
We start with the conclusion~(i). For a cycle of length $2k+1$, the graph is non-bipartite, so Theorem \ref{thm:graphs}(ii) applies.  It is transitive, and since $\lambda_v$ are constant, the ``uniform'' vector $\x^{(0)}=\frac{\bs{1}}{2k+1}$ is a fully supported equilibrium.  This is a unique fully supported equilibrium. Indeed, the sums at each vertex are $c=2/(2k+1)$.  Enumerate the edges clockwise around the cycle.  As~ \[x_i+x_{i+1}=x_{i+1}+x_{i+2}, \quad i=1,2,\dots,\] one has $x_i=x_{i+2}$ for all $i$. Thus, $x_1=x_3=\dots x_{2k+1}$. Finally, $x_{2k+1}+x_1=x_1+x_2$, thus $x_1=x_{2k+1}=x_2$, and $\x$ is constant.  The result follows by Corollary \ref{cor:F}(1).

Enumerate the edges clockwise around the cycle as $1,\dots, 2k$.  Since $I_*$ is deterministic, transitivity gives $I_*=E$.  The uniform vector $x_e=1/(2k)$ is in $\mc{M}$ by Lemma \ref{lem:rr*} since $r_e(\x)=1$ for every $e\in E$.  From Lemma \ref{lem:s*} and Theorem \ref{thm:main} every vertex sum (i.e.~every $s^*_A$) is $k^{-1}$.  Thus $X_{2i}=X_2>0$  and $X_{2i-1}=k^{-1}-X_{2}>0$ for every $i=1,\dots, k$ almost surely.  

Let $c_e=(-1)^e$.  Then $\bs{c}$ is a strong dependence vector and by Proposition~\ref{prop:finite_cycle} 
\begin{equation}
\eta^{\bs{c}}_\infty=\sum_e(-1)^e\log(X_e)=k \log\Big(\frac{X_2}{k^{-1}-X_2}\Big).
\end{equation}
By Proposition \ref{p:Rubin} we have 
\begin{equation}
k \log\Big(\frac{X_2}{k^{-1}-X_2}\Big)=-\sum_e(-1)^e \eta^{(e)}_\infty=\sum_{i=1}^k (\eta^{(2i-1)}_\infty-\eta^{(2i)}_\infty).\label{goat1}
\end{equation}
By Proposition \ref{prop:Hall}, the variables $W_e=\exp(-\eta^{(e)}_\infty-\gamma)$ are independent and distributed as Exp$(1)$.  Thus $U_i=W_{2i}/(W_{2i}+W_{2i-1})\ed U[0,1]$ 
and 
\begin{equation}
\eta^{(2i-1)}_\infty-\eta^{(2i)}_\infty=\log\Big(\frac{W_{2i}}{W_{2i-1}}\Big)=\log\Big(\frac{U_i}{1-U_i}\Big).\label{goat2}
\end{equation}
Combining \eqref{goat1} and \eqref{goat2} completes the proof.
\end{proof}

\section{Half-line $\mathbb{Z}_+$: proof of Theorem \ref{thm:Z+_gen}.}
\label{sec:Z+}

The proof of Theorem~\ref{thm:Z+_gen} is based on coupling between the process on the half-line with processes on intervals. Namely, assume that one keeps only the interval $[0,L]$ with a sufficiently large $L$, with the same firing rates for the vertices. A natural statement (that we prove formally below) is that there exists a coupling between the ``restricted'' process and the initial one, for which their tallies $\widetilde{N}_i(t)$ and $N_i(t)$ satisfy the inequalities 
\[
\widetilde{N}_L(t)\ge N_L(t), \quad \widetilde{N}_{L-1}(t)\le N_{L-1}(t), \quad \widetilde{N}_{L-2}(t)\ge N_{L-2}(t), \, \text{ etc.}
\]
(the vertex $L$ now reinforces only the colour $L$, as there is no colour $L+1$, and this starts the chain of inequalities). Such couplings with two different values $L=2m$ and $L=2m+1$ allow one to obtain for every individual $N_i(t)$ estimates both from below and from above; as $m$ becomes larger and larger, these bounds converge to the same limit.

In order to implement this strategy, we need the following two lemmas, describing the limiting behaviour on an length $L$ interval with intensities $1$ at all vertices inside and $\beta_L$ and $\beta_R$ on the left and right endpoints respectively. Namely, the first lemma addresses even length $L=2m$, and the second one addresses odd length $L=2m-1$.

\begin{lemma}
\label{lem:even_intervals}
Let $G=G_{2m}$ with $m\ge 1$.  Suppose that the firing rates are $\lambda_0=\beta_L>0$, $\lambda_{2m}=\beta_R>0$ and $\lambda_v=1$ for $v=1,\dots, 2m-1$.   If 
\begin{equation}
\label{alphabeta}
\beta_L+(m-1)(1-\beta_R)>0, \quad \text{and }\beta_R+(m-1)(1-\beta_L)>0 
\end{equation}
 then the unique $\x\in \mathbb{F}$ is given by 
\begin{align}
x_{2i}&=\frac{m\beta_R-(m-i)(\beta_L+\beta_R-1)}{m\gamma},
\quad i=1,\dots, m\label{eveneven}\\
x_{2i+1}&=
\frac{m\beta_L-i(\beta_L+\beta_R-1)}{m\gamma},
\quad i=0,\dots, m-1,\label{evenodd}
\end{align}
where $\gamma=\beta_L+\beta_R+m-1$.
\end{lemma}

\begin{proof}
The graph is bipartite so Theorem~\ref{thm:graphs}(i) applies.  The even sums are $s^*_0=\beta_L/\gamma$, $s^*_{2m}=\beta_R/\gamma$ and 
 $s^*_{2i}=1/\gamma$ for $i=1,\dots, m-1$.  The odd sums are all equal to~$s^*_{2i-1}=1/m$, $i=1,\dots,m$.

It now suffices to check that the values $x_i$, given by~\eqref{eveneven} and~\eqref{evenodd}, satisfy the system of equations $S_i(\x)=s^*_i$; note that the solution is unique, as from $x_1=S_0(\x)=s^*_0$ one determines $x_1$, from $x_1+x_2=S_1(\x)=s^*_1$ one determines $x_2$, etc. Finally, the assumption~\eqref{alphabeta} guarantees the positivity of all the coordinates of the constructed solution.
\end{proof}

\begin{lemma}
\label{lem:odd_intervals}
Let $G=G_{2m-1}$ with $m\ge 2$.  Suppose that the firing rates are $\lambda_0=\beta_L>0$, $\lambda_{2m-1}=\beta_R>0$ and $\lambda_v=1$ for $v=1,\dots, 2m-2$.   If $(1-\beta_L)(\beta_R+m-1)>(\beta_R-\beta_L)\vee (m-1)(\beta_R-\beta_L)$ then the unique $\x\in \mathbb{F}$ is given by 
\begin{align}
\label{a1}
x_{2i}&=\frac{(1-\beta_L)(\beta_R+m-1)-i(\beta_R-\beta_L)}{\gamma'}, \quad i=1,\dots, m-1\\
\label{a2}
x_{2i+1}&=\frac{\beta_L(\beta_R+m-1)+i(\beta_R-\beta_L)}{\gamma'}, \quad i=0,\dots, m-1,
\end{align}
if all these quantities are strictly positive
(and where $\gamma'=(\beta_L+m-1)(\beta_R+m-1)$).  Otherwise there is no fully supported equilibrium.
\end{lemma}
\begin{proof}
Again, applying Theorem~\ref{thm:graphs}(i), we get the predicted values $s_i^*$ for a fully supported equilibrium. Namely, the sums at even vertices are $s^*_0=\beta_L/(\beta_L+m-1)$, and $s^*_{2i}=1/(\beta_L+m-1)$ for $i=1,\dots, m-1$.  The sums at odd vertices are
$s^*_{2m-1}=\frac{\beta_R}{\beta_R+m-1}$ and $s^*_{2i-1}=1/(\beta_R+m-1)$ for $i=1,\dots, m-1$.

It suffices to check that the declared values~\eqref{a1},~\eqref{a2} solve the system $S_i(\x)=s^*_i$, and again note that the solution is unique.
\end{proof}
\begin{remark}
\Startdef
For both even length and odd length intervals, if $\beta_L=\beta_R=1/2$ then all $x_j$ are equal.  In other words, the uniform distribution on the edges is the unique fully supported equilibrium.
\Enddef
\end{remark}

\begin{proof}[Proof of Theorem \ref{thm:Z+_gen}]
Consider the behaviour of the model on $\Z_+=\{0,1,2,\dots\}$ with firing rates $\beta,1,1,\dots$, and as in the statement of the Theorem we will label edges according to their right endvertex.    Let $k=2j$ be even, with $j\ge0$.   By coupling (see below) with the process on the interval $[0,2m]$ with firing rates $\beta,1,\dots, 1$ we will have that for each fixed $j$, and $m>j$,
\begin{align}
\liminf_{t \to \infty}\frac{N_{2j+1}(t)}{t}\ge \dfrac{(2+\beta/m)\beta (1-j/m)}{1+\beta/m}. \label{toshow1}
\end{align}
Thus $\liminf_{t \to \infty}t^{-1}N_{2j+1}(t)\ge 2\beta$.  By coupling with the process on the interval $[0,2m-1]$ with firing rates $\beta,1,\dots, 1$ we have that for each $m$,
\begin{align}
\limsup_{t \to \infty}\frac{N_{2j+1}(t)}{t}\le \dfrac{(\beta+j(1-\beta)/m)(2-(1-\beta)/m)}{1-(1-\beta)/m}.\label{toshow2}
\end{align}
Thus $\limsup_{t \to \infty}t^{-1}N_{2j+1}(t)\le 2\beta$.  This proves the claim for odd labelled edges.  The claim for even edges is proved similarly, by getting upper and lower bounds of $2(1-\beta)$.  More specifically, for $j\ge 1$ and $m>j$ we have
\begin{align}
\liminf_{t\to \infty}\frac{N_{2j}(t)}{t}&\ge \frac{(2-(1-\beta)/m)(1-\beta)(1-j/m)}{1-(1-\beta)/m}, \quad \text{and}\label{toshow3}\\
\limsup_{t\to \infty}\frac{N_{2j}(t)}{t}&\le \frac{(2+\beta/m)(1-\beta+j\beta/m)}{1+\beta/m}.\label{toshow4} 
\end{align}

It therefore remains to demonstrate that \eqref{toshow1}, \eqref{toshow2}, \eqref{toshow3}, and \eqref{toshow4} hold (by coupling).   Take a family $\Lambda$ of independent Poisson processes with firing rates $\lambda_0=\beta$ and $\lambda_x=1$ for $x>0$.
  Let $(U_{x,m})_{x \in \Z_+,m \in \N}$ be i.i.d.~standard uniform random variables.  Set $N^{\Z_+}_e(0)=1$ for every $e \in \N$, and $N^{[0,n]}_e(0)=1$ for every $e\in [1,n]$.

The WARM process on $\Z_+$ evolves as follows:  Define $N^{\Z_+}_0(t)=0$ for all $t\ge0$.  When the clock at $x\in \Z_+$ rings for the $m$-th time at time $T_{x,m}$ we add 1 to  the count to the right, i.e.~$N^{\Z_+}_{x+1}(\cdot)$, if 
\begin{equation}
U_{x,m}\le \frac{N^{\Z_+}_{x+1}
(T_{x,m}^-)}{N^{\Z_+}_{x+1}
(T_{x,m}^-)+N^{\Z_+}_{x}
(T_{x,m}^-)},\label{Uxm1}
\end{equation}
	and otherwise we add 1 to the count to the left, i.e.~$N^{\Z_+}_{x}
(\cdot)$.  

The WARM process on $[0,n]$ evolves as follows:   Define $N^{[0,n]}_e(t)=0$ if $e\notin [1,n]$.  When the clock at $x\in [0,n]$ rings for the $m$-th time at time $T_{x,m}$ we add 1 to  $N^{[0,n]}_{x+1}(\cdot)$ if 
\begin{equation}
U_{x,m}\le \frac{N^{[0,n]}_{x+1}
(T_{x,m}^-)}{N^{[0,n]}_{x+1}
(T_{x,m}^-)+N^{[0,n]}_{x}
(T_{x,m}^-)},\label{Uxm2}
\end{equation}
	and otherwise we add 1 to $N^{[0,n]}_{x}(\cdot)$. 
	Note that the right hand side of \eqref{Uxm2} is 1 if $x=0$ and 0 if $x=n$. It should be clear that each process thus defined has the correct law (of the WARM on $\Z_+$ and the WARM on $[0,n]$ respectively).  By definition the two processes have the same sequence of firing times on the vertices of $[0,n]$, and for $x\in [0,n]$ they use the same $U_{x,m}$ variables.

We claim that for every $n\in \N$, and every $t\ge 0$, and $e\in \{1,\dots, n\}$
\begin{align}
N_e^{\Z_+}(t)&\le N_e^{[0,n]}(t), \text{ if $e$ has the same parity as $n$}\label{upper}\\
N_e^{\Z_+}(t)&\ge N_e^{[0,n]}(t), \text{ if $e$ has opposite parity to $n$}.\label{lower}
\end{align} 
This is sufficient to prove \eqref{toshow1}--\eqref{toshow4} as follows.  If $n=2m$ then the edge $2j+1$ has opposite parity to $n$, so $N^{\Z_+}_{2j+1}(t)\ge N^{[0,2m]}_{2j+1}(t)$ for each $t$ by \eqref{lower}.  Take the limits in Lemma \ref{lem:even_intervals} with $\beta_L=\beta\in (0,1)$ and $\beta_R=1$ (whence $\gamma=\beta+m$) and multiply by the total firing rate $c=\beta+2m$ to get
\begin{align}
cx_{2j+1}&=c\frac{\beta(m-j)}{m(\beta+m)}, \quad j=0,\dots, m-1\\
cx_{2j}&=c\frac{m-(m-j)\beta}{m(\beta+m)}, \quad j=1,\dots, m.
\end{align}
Thus,
\[\liminf_{t \to \infty}\frac{N^{\Z_+}_{2j+1}(t)}{t}\ge 
\lim_{t \to \infty}\frac{N_{2j+1}^{[0,2m]}(t)}{t} = cx_{2j+1}=
\dfrac{(2+\beta/m)\beta (1-j/m)}{1+\beta/m},\]
which proves \eqref{toshow1}.  
On the other hand, if $n=2m-1$ then the edge $2j+1$ has the same parity as $n$, and proceeding similarly but using Lemma \ref{lem:odd_intervals} (multiplying by the total firing rate $c'=\beta+2m-1$)
we have $N^{\Z_+}_{2j+1}(t)\le N^{[0,2m-1]}_{2j+1}(t)$ and therefore 
\begin{align}
\limsup_{t \to \infty}\frac{N^{\Z_+}_{2j+1}(t)}{t}\le 
\lim_{t \to \infty}\frac{N_{2j+1}^{[0,2m-1]}(t)}{t}&=c'\cdot \frac{\beta m+j(1-\beta)}{m(\beta+m-1)}\\
&=
\dfrac{(\beta+j(1-\beta)/m)(2-(1-\beta)/m)}{1-(1-\beta)/m}.
\end{align}
This proves \eqref{toshow2}.  
The bounds \eqref{toshow3} and \eqref{toshow4} are similar using 
\begin{align}
\liminf_{t\to \infty}\frac{N^{\Z_+}_{2j}(t)}{t}&\ge \lim_{t\to \infty}\frac{N_{2j}^{[0,2m-1]}(t)}{t}=c'\cdot \frac{(1-\beta)m-j(1-\beta)}{m(\beta+m-1)}\\
\limsup_{t\to \infty}\frac{N^{\Z_+}_{2j}(t)}{t}&\le \lim_{t\to \infty}\frac{N_{2j}^{[0,2m]}(t)}{t}=c\cdot\frac{m-(m-j)\beta}{m(\beta+m)}
\end{align}

To see why \eqref{upper} and \eqref{lower} are true, note that they are trivially true at time $0$.  We will prove them (by induction) at each firing time for the Poisson process on $[0,n]$, using the fact that  the counts do not change outside these firing times. 
Suppose that \eqref{upper} and \eqref{lower} are true for $t$ up to and including the $(\ell-1)$-st firing time in $[0,n]$.  Since nothing changes on $[0,n]$ until the next firing time on this segment, we have that the claims hold up to (but not necessarily including) the $\ell$-th firing time.  

Let $e\in \{1,\dots, n\}$  have the same label as its right endvertex.  At the $\ell$-th firing time (say at $v$ for the $m$th time), if $v\ne e-1,e$ then neither $N^{\Z_+}_e(\cdot)$ nor $N^{[0,n]}_e(\cdot)$ change so the inequality is preserved.  
\begin{enumerate}
\item Suppose that $v=e-1$ (referring to the vertex and edge labels respectively).  Then $e$ is reinforced for the process on $\Z_+$ if and only if  
\begin{equation}
U_{v,m}\le \frac{N^{\Z_+}_{e}
(T_{v,m}^-)}{N^{\Z_+}_{e}
(T_{v,m}^-)+
	N^{\Z_+}_{e-1}
(T_{v,m}^-)},\label{rL'}
	\end{equation}
while $e$ is reinforced for the process on $[0,n]$ if and only if  
\begin{equation}
U_{v,m}\le \frac{N^{[0,n]}_{e}
(T_{v,m}^-)}{N^{[0,n]}_{e}
(T_{v,m}^-)+
	N^{[0,n]}_{e-1}
(T_{v,m}^-)}.\label{rL2'}
	\end{equation}
\begin{enumerate}
\item If $e$ has the same parity as $n$ and \eqref{rL'} holds then we claim that also \eqref{rL2'} holds.
	To see this note that \eqref{rL2'} is trivially true if $v=e-1=0$ since the right hand side of \eqref{rL2'} is 1 in this case (the term $N_{e-1}^{[0,n]}(\cdot)$ is always 0).  
Otherwise, if $e\ne 1$ is of the same parity as $n$ the claim holds  
	since $N^{\Z_+}_{e}(T_{v,m}^-)\le  N^{[0,n]}_{e}(T_{v,m}^-)$ by the induction hypothesis (specifically  \eqref{upper}) and $N^{\Z_+}_{e-1}(T_{v,m}^-)\ge N^{[0,n]}_{e-1}(T_{v,m}^-)$ by the induction hypothesis (specifically \eqref{lower}).  
\item If $e$ does not have the same parity as $n$ then the inequalities under the induction hypothesis are reversed and  \eqref{rL2'} implies \eqref{rL'}.	
	\end{enumerate}
	\item Suppose that $v=e$ (i.e.~$v$ and $e$ have the same label).  Then $e$ is reinforced for the process on $\Z_+$ if and only if  
\begin{equation}
U_{v,m}>\frac{N^{\Z_+}_{e+1}
(T_{v,m}^-)}{N^{\Z_+}_{e+1}
(T_{v,m}^-)+
	N^{\Z_+}_{e}
(T_{v,m}^-)},\label{rL}
	\end{equation}
while $e$ is reinforced for the process on $[0,n]$ if and only if  
\begin{equation}
U_{v,m}>\frac{N^{[0,n]}_{e+1}
(T_{v,m}^-)}{N^{[0,n]}_{e+1}
(T_{v,m}^-)+
	N^{[0,n]}_{e}
(T_{v,m}^-)}.\label{rL2}
	\end{equation}
\begin{enumerate}
\item If $e$ has the same parity as $n$ then by the induction hypothesis $N_e^{\Z_+}(T_{v,m}^-)\le N_e^{[0,n]}(T_{v,m}^-)$ and $N_{e+1}^{\Z_+}(T_{v,m}^-)\ge N_{e+1}^{[0,n]}(T_{v,m}^-)$, so \eqref{rL} implies \eqref{rL2}. When $e=n$, the comparison for edge $e+1$ follows instead from $N_{n+1}^{[0,n]}=0\le N_{n+1}^{\Z_+}$, so no induction hypothesis outside the interval is required.
\item If $e$ does not have the same parity as $n$ then the inequalities are reversed and \eqref{rL2} implies \eqref{rL}.
\end{enumerate}	
\end{enumerate}
Together the above parts (a) show that if $e$ has the same parity as $n$ and the $N_e^{\Z_+}$ increases by 1 at the $m$th firing at $v$ then so does $N_e^{[0,n]}$.  Similarly parts (b) show that if $e$ does not have the same parity as $n$ and the $N_e^{[0,n]}$ increases by 1 at the $m$th firing at $v$ then so does $N_e^{\Z_+}$. This advances the induction for \eqref{upper} and \eqref{lower} and hence completes the proof. Taking a countable intersection of the probability-one convergence events for the finite intervals makes these bounds valid simultaneously for all integer $m$ and all fixed edges.  Sending $m\to\infty$ then gives the asserted limits simultaneously on $\Z_+$.
\end{proof}

\section{More examples: some finite graphs with constant firing rates}  
 \label{sec:examples}
 \label{sec:graphconstant}
In this section we apply the general results to  various examples. We present only the answers here: as it was already discussed at the beginning of Section~\ref{s:proof-intervals}, verification of explicitly presented answers requires only checking conditions of Lemma~\ref{lem:rr*} for one element and linear algebra computations for the intersection~\eqref{eq:M-via-R-prime}. These computations for the examples below are straightforward, and we thus leave them out.

In this section $G=(V,E)$ is a finite graph and vertex selections are uniform $p_{E_v}=1/|V|$ (i.e.~constant firing rates).  We begin with the proof of Corollary~\ref{cor:bipartite_uniform}.  
 
 \begin{proof}[Proof of Corollary \ref{cor:bipartite_uniform}]
Assume $\F\ne\varnothing$ and fix $\x\in\F$. Suppose that there exist leaves $v_1,v_2$ in $V$ of odd and even parity respectively.  Enumerate the edges from $v_1$ to $v_2$ as $e_1,\dots, e_{2m+1}$ for some $m\in \N$.  Note that by Theorem \ref{thm:graphs}(i),  $S_{v_1}=n_1^{-1}$ and 	$S_{v_2}=n_2^{-1}$.  Also $x_{e_1}=1/n_1$ and  $x_{e_{2m+1}}=1/n_2$.  Let $e_1=(v_1,v_1')$.  Then 
\begin{equation}
\frac{1}{n_2}=S_{v_1'}\ge x_{e_2}+x_{e_1}=x_{e_2}+\frac{1}{n_1}.
\end{equation}
Similarly, 
\begin{equation}
\frac{1}{n_1}\ge x_{e_{2m}}+x_{e_{2m+1}}=x_{e_{2m}}+\frac{1}{n_2}.
\end{equation}
In other words, $x_{e_2}\le \frac{1}{n_2}-\frac{1}{n_1}$ and $x_{e_{2m}}\le \frac{1}{n_1}-\frac{1}{n_2}$.   Thus $x_{e_2}\wedge x_{e_{2m}}\le 0$, so there is no such $\x\in \F$.  This proves the first claim.  For the second claim if $\ell(G)=0$ the conclusion is immediate.  Otherwise suppose that $G$ is not a star graph, and let $v$ be a vertex with $\ell=\ell(G)$ leaves as neighbours, and $e$ be an edge incident to $v$ whose other endvertex is not a leaf.  Declare $v$ to be even.  Then 
\[\frac{1}{n_2}=S_v\ge \frac{\ell}{n_1}+x_{e}.\]
If $x_e>0$ then $1/n_2>\ell/n_1$ as claimed.
\end{proof}

Let us first recall two classes of graphs that we have handled explicitly in Theorems \ref{thm:intervals} and \ref{thm:cycle}.  Odd cycles yield a deterministic limit (see e.g.~the triangle in Example \ref{exa:triangles}) below  while even cycles yield a random (absolutely continuous) limit (see e.g.~the square in Example \ref{exa:square+}) below.

\begin{example}[Intervals]
\Startdef Recall from Theorem \ref{thm:intervals} that intervals of odd length and even length have very different behaviour.

\noindent
\begin{tabular}{lll}
	\begin{tikzpicture}[scale=1.7]
\node at (1.8,0) {};	\node[circle,fill=black,scale=.5,label=below:{$$}] (A) at (0,0) {};
	\node[circle,fill=black,scale=.5,label=below:{$$}] (B) at (0.5,1) {};
	\node[circle,fill=black,scale=.5,label=below:{$$}] (C) at (1,0) {};
	\node[circle,fill=black,scale=.5,label=below:{$$}] (D) at (1.5,1) {};
	\draw[thick] (A)--(B);
	\draw[thick] (C)--(D);
	\draw[thick,dashed] (B)--(C);
	\node[scale=3/4] at (0.05,0.5) {$1/2$};
	\node[scale=3/4] at (1.45,0.5) {$1/2$};
	\end{tikzpicture}
	&
	\begin{tikzpicture}[scale=1.7]
\node at (2.5,0) {};	\node[circle,fill=black,scale=.5,label=below:{$$}] (A) at (0,0) {};
	\node[circle,fill=black,scale=.5,label=below:{$$}] (B) at (0.5,1) {};
	\node[circle,fill=black,scale=.5,label=below:{$$}] (C) at (1,0) {};
	\node[circle,fill=black,scale=.5,label=below:{$$}] (D) at (1.5,1) {};
		\node[circle,fill=black,scale=.5,label=below:{$$}] (E) at (2,0) {};
	\draw[thick] (A)--(B)--(C)--(D)--(E);
	\node[scale=3/4] at (0.05,0.5) {$2/6$};
	\node[scale=3/4] at (1.45,0.5) {$1/6$};
		\node[scale=3/4] at (1.95,0.5) {$2/6$};
	\node[scale=3/4] at (0.55,0.5) {$1/6$};
	\end{tikzpicture}
	
&
	\begin{tikzpicture}[scale=1.7]
	\node[circle,fill=black,scale=.5,label=below:{$$}] (A) at (0,0) {};
	\node[circle,fill=black,scale=.5,label=below:{$$}] (B) at (0.5,1) {};
	\node[circle,fill=black,scale=.5,label=below:{$$}] (C) at (1,0) {};
	\node[circle,fill=black,scale=.5,label=below:{$$}] (D) at (1.5,1) {};
		\node[circle,fill=black,scale=.5,label=below:{$$}] (E) at (2,0) {};
\node[circle,fill=black,scale=.5,label=below:{$$}] (F) at (2.5,1) {};		
		
	\draw[thick] (A)--(B);
	\draw[thick] (C)--(D);
	\draw[thick] (E)--(F);
	
\draw[thick,dashed] (B)--(C);
	\draw[thick,dashed] (D)--(E);
	\node[scale=3/4] at (0.05,0.5) {$1/3$};

		\node[scale=3/4] at (2.5,0.5) {$1/3$};
	\node[scale=3/4] at (1.05,0.5) {$1/3$};
	\end{tikzpicture}	
\end{tabular}

\noindent For odd length intervals alternating edges do not survive.  For even length intervals all edges survive.\Enddef
\end{example}

\begin{example}\label{exa:fish}
\Startdef 
Recall the fish graphs of Example \ref{ex:fish}.

\begin{tabular}{lr}
\begin{tikzpicture}[scale=1.7]
	\node[circle,fill=black,scale=.5,label=below:{$$}] (A) at (0,0) {};
	\node[circle,fill=black,scale=.5,label=below:{$$}] (B) at (1,1) {};
	\node[circle,fill=black,scale=.5,label=below:{$$}] (C) at (2,0) {};
	\node[circle,fill=black,scale=.5,label=below:{$$}] (D) at (1,-1) {};
	\node[circle,fill=black,scale=.5,label=below:{$$}] (E) at (3,1) {};
	\node[circle,fill=black,scale=.5,label=below:{$$}] (F) at (3,-1) {};
	\draw[thick] (B)--(A)--(D);
	\draw[thick] (E)--(C)--(F);
	\draw[thick,dashed] (B)--(C)--(D);
		\node[scale=3/4] at (0.4,0.7) {$1/4$};
				\node[scale=3/4] at (0.4,-0.7) {$1/4$};
	\node[scale=3/4] at (2.5,0.7) {$1/4$};
		\node[scale=3/4] at (2.5,-0.7) {$1/4$};

	\end{tikzpicture}

&

\begin{tikzpicture}[scale=1.7]
\node at (-1,0) {};	\node[circle,fill=black,scale=.5,label=below:{$$}] (A) at (0,0) {};
	\node[circle,fill=black,scale=.5,label=below:{$$}] (B) at (1,1) {};
	\node[circle,fill=black,scale=.5,label=below:{$$}] (C) at (2,0) {};
	\node[circle,fill=black,scale=.5,label=below:{$$}] (D) at (1,-1) {};
	\node[circle,fill=black,scale=.5,label=below:{$$}] (E) at (3,1) {};
	\node[circle,fill=black,scale=.5,label=below:{$$}] (F) at (3,-1) {};
	\draw[thick] (B)--(A)--(D)--(C)--(B);
	\draw[thick,dashed] (E)--(C)--(F);
	\draw[thick] (E)--(F);
		\node[scale=3/4] at (0.4,0.7) {$a$};
				\node[scale=3/4] at (0.4,-0.7) {$1/3-a$};
	\node[scale=3/4] at (1.7,0.7) {$1/3-a$};
		\node[scale=3/4] at (1.5,-0.7) {$a$};
		\node[scale=3/4] at (3.25,0) {$1/3$};
	\end{tikzpicture}
\end{tabular}
\Enddef
\end{example}

\begin{example}[A triangle with leaves]
\label{exa:triangles_with_leaves}
\Startdef Consider a triangle with one or more leaves added.

\begin{tabular}{lcr}
\begin{tikzpicture}[scale=1.7]
	\node[circle,fill=black,scale=.5,label=below:{$$}] (A) at (0,0) {};
	\node[circle,fill=black,scale=.5,label=below:{$$}] (B) at (1,0) {};
	\node[circle,fill=black,scale=.5,label=below:{$$}] (C) at (1/2,1) {};
	\node[circle,fill=black,scale=.5,label=below:{$$}] (D) at (1.5,1) {};
	\draw[thick] (A)--(C);
	\draw[thick] (B)--(D);
\draw[thick,dashed] (A)--(B)--(C);
\node[scale=3/4] at (0.05,0.5) {$1/2$};
\node[scale=3/4] at (1.45,0.5) {$1/2$};	
	\end{tikzpicture}
&
\begin{tikzpicture}[scale=1.7]
	\node[circle,fill=black,scale=.5,label=below:{$$}] (A) at (0,0) {};
	\node[circle,fill=black,scale=.5,label=below:{$$}] (B) at (1,0) {};
	\node[circle,fill=black,scale=.5,label=below:{$$}] (C) at (1/2,1) {};
\node[circle,fill=black,scale=.5,label=below:{$$}] (D) at (1.5,1) {};
\node[circle,fill=black,scale=.5,label=below:{$$}] (E) at (-0.5,1) {};	
	\draw[thick] (E)--(A)--(C)--(B)--(D);
	\draw[thick,dashed] (A)--(B);


\node[scale=3/4] at (-0.45,0.5) {$2/6$};
\node[scale=3/4] at (0.1,0.5) {$1/6$};
\node[scale=3/4] at (1.45,0.5) {$2/6$};
\node[scale=3/4] at (0.9,0.5) {$1/6$};

	\end{tikzpicture}
	
& \begin{tikzpicture}[scale=1.7]
	\node[circle,fill=black,scale=.5,label=below:{$$}] (A) at (0,0) {};
	\node[circle,fill=black,scale=.5,label=below:{$$}] (B) at (1,0) {};
	\node[circle,fill=black,scale=.5,label=below:{$$}] (C) at (1/2,1) {};
\node[circle,fill=black,scale=.5,label=below:{$$}] (D) at (2,0) {};
\node[circle,fill=black,scale=.5,label=below:{$$}] (E) at (-1,0) {};	
\node[circle,fill=black,scale=.5,label=below:{$$}] (F) at (-0.5,1) {};
	\draw[thick] (E)--(A);
	\draw[thick] (B)--(D);
	\draw[thick] (C)--(F);
	\draw[thick,dashed] (A)--(B)--(C)--(A);

\node[scale=3/4] at (-0.5,-0.1) {$1/3$};

\node[scale=3/4] at (0,1.1) {$1/3$};

\node[scale=3/4] at (1.5,-0.1) {$1/3$};
	
	\end{tikzpicture}	
	
\end{tabular}	

\Enddef
\end{example}

\begin{example}[Squares with added leaves]
\Startdef 
Here are four cases of a square graph with one or two edges appended at different vertices.

\begin{tabular}{lr}
	\begin{tikzpicture}[scale=1.7]
	\node[circle,fill=black,scale=.5,label=below:{$$}] (A) at (0,0) {};
	\node[circle,fill=black,scale=.5,label=below:{$$}] (B) at (0,1) {};
	\node[circle,fill=black,scale=.5,label=below:{$$}] (C) at (1,1) {};
	\node[circle,fill=black,scale=.5,label=below:{$$}] (D) at (1,0) {};

	\node[circle,fill=black,scale=.5,label=below:{$$}] (E) at (2,0) {};

	\draw[thick] (A)--(B)--(C)--(D)--(A);
	\draw[thick] (D)--(E);
	\node[scale=3/4] at (-0.1,0.5) {$a$};
	\node[scale=3/4] at (0.5,1.1) {$1/2-a$};
		\node[scale=3/4] at (0.5,-0.1) {$1/3-a$};	
\node[scale=3/4] at (1.3,0.5) {$a-1/6$};
\node[scale=3/4] at (1.5,-0.1) {$1/3$};	
	\end{tikzpicture}
&
	\begin{tikzpicture}[scale=1.7]
	\node[circle,fill=black,scale=.5,label=below:{$$}] (A) at (0,0) {};
	\node[circle,fill=black,scale=.5,label=below:{$$}] (B) at (0,1) {};
	\node[circle,fill=black,scale=.5,label=below:{$$}] (C) at (1,1) {};
	\node[circle,fill=black,scale=.5,label=below:{$$}] (D) at (1,0) {};

	\node[circle,fill=black,scale=.5,label=below:{$$}] (E) at (2,0) {};
	
	\node[circle,fill=black,scale=.5,label=below:{$$}] (F) at (2,1) {};	
	\draw[thick,dashed] (B)--(C)--(D)--(A);
		\draw[thick] (A)--(B);
	\draw[thick] (D)--(E);
		\draw[thick] (C)--(F);
	\node[scale=3/4] at (-0.2,0.5) {$1/3$};
	\node[scale=3/4] at (0.5,1.1) {};
		\node[scale=3/4] at (0.5,-0.1) {};	
\node[scale=3/4] at (1.3,0.5) {};
\node[scale=3/4] at (1.5,-0.1) {$1/3$};
\node[scale=3/4] at (1.5,1.1) {$1/3$};	
	\end{tikzpicture}
\\
\begin{tikzpicture}[scale=1.7]
	\node[circle,fill=black,scale=.5,label=below:{$$}] (A) at (0,0) {};
	\node[circle,fill=black,scale=.5,label=below:{$$}] (B) at (0,1) {};
	\node[circle,fill=black,scale=.5,label=below:{$$}] (C) at (1,1) {};
	\node[circle,fill=black,scale=.5,label=below:{$$}] (D) at (1,0) {};

	\node[circle,fill=black,scale=.5,label=below:{$$}] (E) at (2,0) {};
	
	\node[circle,fill=black,scale=.5,label=below:{$$}] (F) at (-1,1) {};	
	\draw[thick] (B)--(C)--(D)--(A);
		\draw[thick] (A)--(B);
	\draw[thick] (D)--(E);
		\draw[thick] (B)--(F);
	\node[scale=3/4] at (-0.2,0.5) {};
	\node[scale=3/4] at (0.5,1.1) {$a$};
\node[scale=3/4] at (-0.5,1.1) {$1/4$};	
\node[scale=3/4] at (0.5,-0.1) {$a$};
\node[scale=3/4] at (1.3,0.5) {$1/4-a$};
\node[scale=3/4] at (-0.3,0.5) {$1/4-a$};
\node[scale=3/4] at (1.5,-0.1) {$1/4$};
	\end{tikzpicture}
	&
	\begin{tikzpicture}[scale=1.7]
	\node[circle,fill=black,scale=.5,label=below:{$$}] (A) at (0,0) {};
	\node[circle,fill=black,scale=.5,label=below:{$$}] (B) at (1,0) {};
	\node[circle,fill=black,scale=.5,label=below:{$$}] (C) at (1,1) {};
	\node[circle,fill=black,scale=.5,label=below:{$$}] (D) at (0,1) {};
	\node[circle,fill=black,scale=.5,label=below:{$$}] (E) at (0.5,1.5) {};
	\draw[thick] (A)--(B)--(C)--(D)--(A);
	\draw[thick] (D)--(E)--(C);
		\node[scale=3/4] at (0.1,1.3) {$1/5$};
				\node[scale=3/4] at (0.9,1.3) {$1/5$};
	\node[scale=3/4] at (-0.1,0.5) {$a$};
		\node[scale=3/4] at (1.1,0.5) {$a$};
	\node[scale=3/4] at (0.5,-0.1) {$2/5-a$};
\node[scale=3/4] at (0.5,0.9) {$1/5-a$};
	\end{tikzpicture}
	\end{tabular}

\Enddef	
\end{example}

\begin{example}[Square with  extra edges]
\label{exa:square+} 
\Startdef 
Here we have the square, the square with an extra diagonal, and a square with two added diagonals (the complete graph).

\begin{tabular}{lcr}	
	
 \begin{tikzpicture}[scale=1.7]
	\node[circle,fill=black,scale=.5,label=below:{$$}] (A) at (0,0) {};
	\node[circle,fill=black,scale=.5,label=below:{$$}] (B) at (1,0) {};
	\node[circle,fill=black,scale=.5,label=below:{$$}] (C) at (1,1) {};
	\node[circle,fill=black,scale=.5,label=below:{$$}] (D) at (0,1) {};
	\draw[thick] (A)--(B)--(C)--(D)--(A);
	\node[scale=3/4] at (1/2,1.1) {$a$};
	\node[scale=3/4] at (1/2,-0.1) {$a$};
	\node[scale=3/4] at (-0.3,1/2) {$1/2-a$};
	\node[scale=3/4] at (1.3,1/2) {$1/2-a$};
	\end{tikzpicture}
&
\begin{tikzpicture}[scale=1.7]
	\node[circle,fill=black,scale=.5,label=below:{$$}] (A) at (0,0) {};
	\node[circle,fill=black,scale=.5,label=below:{$$}] (B) at (1,0) {};
	\node[circle,fill=black,scale=.5,label=below:{$$}] (C) at (1,1) {};
	\node[circle,fill=black,scale=.5,label=below:{$$}] (D) at (0,1) {};
	\draw[thick] (A)--(B)--(C)--(D)--(A);
	\draw[thick,dashed] (A)--(C);
	\node[scale=3/4] at (1/2,1.1) {$a$};
	\node[scale=3/4] at (1/2,-0.1) {$a$};
	\node[scale=3/4] at (-0.3,1/2) {$1/2-a$};
	\node[scale=3/4] at (1.3,1/2) {$1/2-a$};
	\end{tikzpicture}
&
\begin{tikzpicture}[scale=1.7]
	\node[circle,fill=black,scale=.5,label=below:{$$}] (A) at (0,0) {};
	\node[circle,fill=black,scale=.5,label=below:{$$}] (B) at (1,0) {};
	\node[circle,fill=black,scale=.5,label=below:{$$}] (C) at (1,1) {};
	\node[circle,fill=black,scale=.5,label=below:{$$}] (D) at (0,1) {};
	\draw[thick] (A)--(B)--(C)--(D)--(A);
	\draw[thick] (A)--(C);
	\draw[thick] (B)--(D);
	\node[scale=3/4] at (1/2,1.1) {$a$};
	\node[scale=3/4] at (1/2,-0.1) {$a$};
	\node[scale=3/4] at (-0.5,1/2) {$1/2-a-b$};
	\node[scale=3/4] at (1.5,1/2) {$1/2-a-b$};
	\node[scale=3/4] at (1/3,3/4) {$b$};
	\node[scale=3/4] at (1/3,1/4) {$b$};
	\end{tikzpicture}
\end{tabular}

\Enddef
\end{example}

\begin{example}
\label{exa:sqsq+}
\Startdef 
In this example we start with two squares sharing an edge, and then add one or more diagonal edges.
	
\begin{tabular}{lr}
\begin{tikzpicture}[scale=1.7]
	\node[circle,fill=black,scale=.5,label=below:{$$}] (A) at (0,0) {};
	\node[circle,fill=black,scale=.5,label=below:{$$}] (B) at (1,0) {};
	\node[circle,fill=black,scale=.5,label=below:{$$}] (C) at (1,1) {};
	\node[circle,fill=black,scale=.5,label=below:{$$}] (D) at (0,1) {};
	\node[circle,fill=black,scale=.5,label=below:{$$}] (E) at (2,0) {};
	\node[circle,fill=black,scale=.5,label=below:{$$}] (F) at (2,1) {};
	\draw[thick] (A)--(B)--(C)--(D)--(A);
	\draw[thick] (B)--(E)--(F)--(C)--(B);
	
	\node[scale=3/4] at (1/2,1.1) {$a$};
	\node[scale=3/4] at (1/2,-0.1) {$a$};
	\node[scale=3/4] at (-0.3,1/2) {$1/3-a$};
		\node[scale=3/4] at (3/2,1.1) {$b$};
	\node[scale=3/4] at (3/2,-0.1) {$b$};
	\node[scale=3/4] at (2.3,1/2) {$1/3-b$};	
		\node[scale=3/4] at (1,1/2) {$1/3-a-b$};	
	\end{tikzpicture}
&\begin{tikzpicture}[scale=1.7]
	\node[circle,fill=black,scale=.5,label=below:{$$}] (A) at (0,0) {};
	\node[circle,fill=black,scale=.5,label=below:{$$}] (B) at (1,0) {};
	\node[circle,fill=black,scale=.5,label=below:{$$}] (C) at (1,1) {};
	\node[circle,fill=black,scale=.5,label=below:{$$}] (D) at (0,1) {};
	\node[circle,fill=black,scale=.5,label=below:{$$}] (E) at (2,0) {};
	\node[circle,fill=black,scale=.5,label=below:{$$}] (F) at (2,1) {};
	\draw[thick] (A)--(B)--(C)--(D)--(A);
	\draw[thick] (B)--(E)--(F)--(C)--(B);
	\draw[thick,dashed] (A)--(C);
	\node[scale=3/4] at (1/2,1.1) {$a$};
	\node[scale=3/4] at (1/2,-0.1) {$a$};
	\node[scale=3/4] at (-0.3,1/2) {$1/3-a$};
		\node[scale=3/4] at (3/2,1.1) {$b$};
	\node[scale=3/4] at (3/2,-0.1) {$b$};
	\node[scale=3/4] at (2.3,1/2) {$1/3-b$};	
		\node[scale=3/4] at (1,1/4) {$1/3-a-b$};	
	\end{tikzpicture}
	\\
 \begin{tikzpicture}[scale=1.7]
	\node[circle,fill=black,scale=.5,label=below:{$$}] (A) at (0,0) {};
	\node[circle,fill=black,scale=.5,label=below:{$$}] (B) at (1,0) {};
	\node[circle,fill=black,scale=.5,label=below:{$$}] (C) at (1,1) {};
	\node[circle,fill=black,scale=.5,label=below:{$$}] (D) at (0,1) {};
	\node[circle,fill=black,scale=.5,label=below:{$$}] (E) at (2,0) {};
	\node[circle,fill=black,scale=.5,label=below:{$$}] (F) at (2,1) {};
	\draw[thick] (A)--(B)--(C)--(D)--(A);
	\draw[thick] (B)--(E)--(F)--(C)--(B);
	
	\node[scale=3/4] at (1/2,1.1) {$a$};
	\node[scale=3/4] at (1/2,-0.1) {$a$};
	\node[scale=3/4] at (-0.3,1/2) {$1/3-a$};
		\node[scale=3/4] at (3/2,1.1) {$b$};
	\node[scale=3/4] at (3/2,-0.1) {$b$};
	\node[scale=3/4] at (2.3,1/2) {$1/3-b$};	
		\node[scale=3/4] at (1,1/4) {$1/3-a-b$};	
	\draw[thick,dashed] (A)--(C);
	\draw[thick,dashed] (C)--(E);
	\end{tikzpicture}

&
 \begin{tikzpicture}[scale=1.7]
	\node[circle,fill=black,scale=.5,label=below:{$$}] (A) at (0,0) {};
	\node[circle,fill=black,scale=.5,label=below:{$$}] (B) at (1,0) {};
	\node[circle,fill=black,scale=.5,label=below:{$$}] (C) at (1,1) {};
	\node[circle,fill=black,scale=.5,label=below:{$$}] (D) at (0,1) {};
	\node[circle,fill=black,scale=.5,label=below:{$$}] (E) at (2,0) {};
	\node[circle,fill=black,scale=.5,label=below:{$$}] (F) at (2,1) {};
	\draw[thick] (A)--(B)--(C)--(D)--(A);
	\draw[thick] (B)--(E)--(F)--(C)--(B);
	
	\node[scale=3/4] at (1/2,1.1) {$a$};
	\node[scale=3/4] at (1/2,-0.1) {$c$};
	\node[scale=3/4] at (-0.3,1/2) {$1/3-a$};
	\node[scale=3/4] at (0.5,3/4) {$a-c$};
		\node[scale=3/4] at (1.5,1/4) {$a-c$};
	\node[scale=3/4] at (3/2,1.1) {$c+b-a$};
		\node[scale=3/4] at (1,0.5) {$1/3-a-b$};
	\node[scale=3/4] at (3/2,-0.1) {$b$};
	\node[scale=3/4] at (2.3,1/2) {$1/3-b$};	
	\draw[thick] (A)--(C);
	\draw[thick] (B)--(F);
	\end{tikzpicture}
	\end{tabular}

\Enddef
\end{example}	
	
\begin{example}[Combining triangles]
\label{exa:triangles}
\Startdef 

\begin{tabular}{lr}
\begin{tikzpicture}[scale=1.7]
	\node[circle,fill=black,scale=.5,label=below:{$$}] (A) at (0,0) {};
	\node[circle,fill=black,scale=.5,label=below:{$$}] (B) at (1,0) {};
	\node[circle,fill=black,scale=.5,label=below:{$$}] (C) at (1/2,1) {};
	\draw[thick] (A)--(B)--(C)--(A);
	\node[scale=3/4] at (0.9,0.5) {$1/3$};
	\node[scale=3/4] at (1/2,-0.1) {$1/3$};
	\node[scale=3/4] at (0.1,1/2) {$1/3$};
	\end{tikzpicture} &
	\begin{tikzpicture}[scale=1.7]
\node[circle,fill=black,scale=.5,label=below:{$$}] (A) at (0,0) {};
	\node[circle,fill=black,scale=.5,label=below:{$$}] (B) at (1,0) {};
	\node[circle,fill=black,scale=.5,label=below:{$$}] (C) at (1/2,1) {};
\node[circle,fill=black,scale=.5,label=below:{$$}] (M) at (2,0) {};
\node[circle,fill=black,scale=.5,label=below:{$$}] (N) at (1.5,1) {};	
	
	\draw[thick] (A)--(B)--(C)--(A);
	\draw[thick] (B)--(M)--(N)--(B);	
	
	\node[scale=3/4] at (0.6,0.5) {$a$};
	\node[scale=3/4] at (1/2,-0.1) {$a$};
	\node[scale=3/4] at (-0.1,1/2) {$2/5-a$};
	
	\node[scale=3/4] at (2.1,0.5) {$1/5+a$};
	\node[scale=3/4] at (3/2,-0.1) {$1/5-a$};
	\node[scale=3/4] at (1.2,1/2) {$1/5-a$};	

	\end{tikzpicture}
\\
\begin{tikzpicture}[scale=1.7]
	\node[circle,fill=black,scale=.5,label=below:{$$}] (A) at (0,0) {};
	\node[circle,fill=black,scale=.5,label=below:{$$}] (C) at (1,0) {};
	\node[circle,fill=black,scale=.5,label=below:{$$}] (B) at (1/2,1) {};
	\node[circle,fill=black,scale=.5,label=below:{$$}] (D) at (3/2,1) {};
\node[circle,fill=black,scale=.5,label=below:{$$}] (E) at (2,0) {};	
	\draw[thick] (A)--(B)--(C)--(D)--(E)--(C)--(A);
	\draw[thick] (D)--(B);
	\node[scale=3/4] at (0.85,0.5) {$b$};
	\node[scale=3/4] at (1.15,0.5) {$a$};
	\node[scale=3/4] at (1,1.1) {$1/5-a-b$};	
	
	\node[scale=3/4] at (1/2,-0.1) {$1/5-a$};
	\node[scale=3/4] at (-0.1,1/2) {$1/5+a$};
	\node[scale=3/4] at (3/2,-0.1) {$1/5-b$};
	\node[scale=3/4] at (2.1,1/2) {$1/5+b$};	
	
	\end{tikzpicture}
	&
	\begin{tikzpicture}[scale=1.7]
	\node[circle,fill=black,scale=.5,label=below:{$$}] (A) at (0,0) {};
	\node[circle,fill=black,scale=.5,label=below:{$$}] (B) at (1/2,1) {};
	\node[circle,fill=black,scale=.5,label=below:{$$}] (C) at (1,0) {};
	\node[circle,fill=black,scale=.5,label=below:{$$}] (D) at (2,0) {};
	\node[circle,fill=black,scale=.5,label=below:{$$}] (E) at (2.5,1) {};
	\node[circle,fill=black,scale=.5,label=below:{$$}] (F) at (3,0) {};
	\draw[thick] (A)--(B)--(C)--(A);
	\draw[thick] (C)--(D)--(E)--(F)--(D);

		\node[scale=3/4] at (0.1,0.5) {$a$};
				\node[scale=3/4] at (0.5,-0.1) {$1/3-a$};
				\node[scale=3/4] at (1.1,0.5) {$1/3-a$};
					\node[scale=3/4] at (1.5,-0.1) {$2a-1/3$};
					
	\node[scale=3/4] at (1.9,0.5) {$1/3-a$};

		\node[scale=3/4] at (2.5,-0.1) {$1/3-a$};
		\node[scale=3/4] at (2.9,0.5) {$a$};
	\end{tikzpicture}
\end{tabular}
  
\end{example}

\subsection*{Acknowledgments} 
This work was supported under Australian Research Council's Discovery Programme (Future Fellowship project number FT160100166).  The authors thank Christian Hirsch for discussions at the beginning of this project.  ChatGPT 6.0 Sol was used to provide a proof of ``non-convergence to unstable equilibria''.

\bibliographystyle{plain}

\end{document}